\documentclass[12pt,centertags,oneside]{amsart}
\usepackage{amsmath,amstext,amsthm,amscd,typearea,hyperref}
\usepackage{amssymb}
\usepackage{a4wide}
\usepackage[mathscr]{eucal}
\usepackage{mathrsfs}
\usepackage{typearea}
\usepackage{charter}
\usepackage{pdfsync}
\usepackage{stmaryrd}
\usepackage[T1]{fontenc}
\usepackage{enumitem}

\usepackage{calc}

\usepackage{changepage}

\usepackage[a4paper,width=16.5cm,top=3cm,bottom=3cm]{geometry}

\numberwithin{equation}{section}

\usepackage[french,english]{babel}

\allowdisplaybreaks
\emergencystretch=\maxdimen
\usepackage{multicol}

\usepackage{xcolor}

\newtheorem{theorem}{Theorem}[section]

\newtheorem{proposition}[theorem]{Proposition}

\newtheorem{lemma}[theorem]{Lemma}

\newtheorem{example}[theorem]{Example}

\newtheorem*{definition*}{Definition}

\newcommand{\cali}[1]{\mathscr{#1}}

\newcommand{\Euc}{\mathrm{Euc}}

\renewcommand{\Re}{\mathop{\mathrm{Re}}}

\newcommand{\dist}{\mathop{\mathrm{dist}}\nolimits}

\newcommand{\ddc}{{\rm dd^c}}
\newcommand{\dc}{{\rm d^c}}

\newcommand{\dd}{{\rm d}}

\newcommand{\dbar}{\overline\partial}

\newcommand{\vep}{\varepsilon}
\newcommand{\1}{{\bf 1}}
\newcommand{\Var}{{\rm Var}}

\newcommand{\Lip}{\mathop{\mathrm{Lip}}\nolimits}

\newcommand{\Cc}{\cali{C}}

\newcommand{\Ec}{\cali{E}}
\newcommand{\Fc}{\cali{F}}

\newcommand{\Qc}{\cali{Q}}
\newcommand{\Rc}{\cali{R}}

\newcommand{\B}{\mathbb{B}}

\newcommand{\C}{\mathbb{C}}

\newcommand{\N}{\mathbb{N}}

\newcommand{\R}{\mathbb{R}}
\newcommand{\Sb}{\mathbb{S}}

\newcommand{\lp}{\langle}
\newcommand{\rp}{\rangle}

\newcommand{\norm}[1]{\lVert#1\rVert}

\newcommand{\g}{{\mathbf g}}

\newcommand{\oF}{\mathcal{F}}
\newcommand{\oP}{\mathcal{P}}

\newcommand{\oL}{\mathcal{L}}
\newcommand{\diam}{{\rm diam}}
\newcommand{\oI}{\mathcal{I}}

\newcommand{\oK}{\mathcal{K}}
\newcommand{\oG}{\mathcal{G}}

\newcommand{\bE}{\mathbf{E}}

\newcommand{\boldsym}[1]{\boldsymbol{#1}}

\newcommand\bz{\boldsym{z}}
\newcommand\bx{\boldsym{x}}
\newcommand\by{\boldsym{y}}
\newcommand\bw{\boldsym{w}}
\newcommand\ba{\boldsym{a}}

\newcommand\bu{\boldsym{u}}
\newcommand\bv{\boldsym{v}}

\newcommand{\tG}{\widetilde{G}}

\newcommand{\fb}{\mathfrak b}

\newcommand{\fR}{\mathfrak{R}}

\newcommand{\fB}{\mathfrak{B}}
\newcommand{\fG}{\mathfrak{G}}
\newcommand{\fI}{\mathfrak{I}}
\newcommand{\fh}{\mathfrak{h}}
\newcommand{\fp}{\mathfrak{p}}

\newcommand{\se}{\mathsf e}
\newcommand{\sd}{\mathsf d}
\newcommand{\sr}{\mathsf r}
\newcommand{\sa}{\mathsf a}
\newcommand{\sbb}{\mathsf b}

\newcommand{\sm}{\mathsf m}

\newcommand{\sD}{\mathsf D}

\newcommand{\sA}{\mathsf A}
\newcommand{\sB}{\mathsf B}
\newcommand{\sC}{\mathsf C}
\newcommand{\sF}{\mathsf F}

\newcommand{\sG}{\mathsf G}



\usepackage{fancyhdr}
\title{Central limit theorem for energies of determinantal point processes on complex manifolds II}

\author{Hao Wu}
\address{School of Mathematics,  Nanjing University - Nanjing - China 210093}
\email{haowu@nju.edu.cn}

\date{}
\thanks{}

\begin{document}

\begin{abstract}
We study the Green energy of the Bergman determinantal point process associated with a positive holomorphic line bundle on a compact K\"ahler manifold. The Green energy is the sum of a logarithmic potential in the sense of Dinh and Sibony over ordered pairs of distinct particles. In every complex dimension, we derive the asymptotics for expectation and variance. We prove a central limit theorem in complex dimensions one and two. In higher dimensions, we prove it under a condition on the integrals of the diagonal Bergman kernel coefficients with the Green function.
\end{abstract}

\clearpage\maketitle
\thispagestyle{empty}


\medskip


\setcounter{tocdepth}{1}
 
\tableofcontents\normalfont

\section{Introduction}

\textit{Bergman determinantal point processes} are associated with spaces of holomorphic sections of tensor powers of a positive holomorphic line bundle on a compact K\"ahler manifold. The Bergman kernel determines the correlation functions of these processes.

In Part~I \cite{wu-clt-1}, the author proved a central limit theorem for the Green energy of Bergman determinantal point processes on compact Riemann surfaces. The Green energy is the sum of the Green function over ordered pairs of distinct particles. 

If $X$ is a Riemann surface, the diagonal in $X\times X$ is a divisor, so its integration current has bidegree $(1,1)$, the same bidegree as $\ddc$ of a scalar potential. In complex dimension $d\geq2$, the diagonal has codimension $d$ and its integration current has bidegree $(d,d)$.
To construct a scalar logarithmic potential, we work on the blow-up along the diagonal, whose preimage is a divisor. Off the diagonal, the blow-up map is an isomorphism, so the logarithmic potential on the blow-up defines the pair interaction. Its sum over ordered pairs of distinct particles defines the Green energy.

\subsection{The Bergman determinantal point process}
Let $X$ be a connected compact K\"ahler manifold of complex dimension $d\geq1$.  Let $\oL$ be a positive holomorphic line bundle on $X$ endowed with a smooth Hermitian metric $\fh$. For a local non-vanishing holomorphic frame $e$ of $\oL$, the curvature form is
$$ c_1(\oL,\fh):=-\ddc\log|e|_\fh. $$
We use the conventions $\dc:={i\over2\pi}(\dbar-\partial)$ and $\ddc={i\over\pi}\partial\dbar$.
 We assume that $c_1(\oL,\fh)$ is strictly positive and put
$$ \omega:=c_1(\oL,\fh)\Big(\int_X c_1(\oL,\fh)^d\Big)^{-1/d},\qquad \mathbf V:={1\over d!}\int_X c_1(\oL,\fh)^d. $$
Here $\omega^d$ denotes the $d$-fold exterior product of $\omega$. Then $c_1(\oL,\fh)=(d!\mathbf V)^{1/d}\omega$ and $\int_X\omega^d=1$.   We denote by $\dist$ the Riemannian distance induced by $\omega$.

For a positive integer $n$, let $\oL^n:=\oL^{\otimes n}$ and $\fh_n:=\fh^{\otimes n}$. The induced norm satisfies $|v^{\otimes n}|_{\fh_n}=|v|_\fh^n$ for $v$ in the fiber $\oL_x$ at $x\in X$. We denote the vector space of global holomorphic sections of $\oL^n$ by $H^0(X,\oL^n)$. By the Hirzebruch--Riemann--Roch theorem and Kodaira vanishing theorem (see \cite{ma-book}),
$$ N:=\dim_{\C}H^0(X,\oL^n)=\mathbf V n^d+O(n^{d-1}). $$
We always let $N$ tend to infinity through these dimensions. Denote the Hermitian product on each fiber by $(\cdot,\cdot)_n$. We equip $H^0(X,\oL^n)$ with the inner product
$$ \lp s_1,s_2\rp_n:=\int_X(s_1(x),s_2(x))_n\,\omega^d(x). $$
For $n$ sufficiently large, choose an orthonormal basis $S_n:=(s_1,s_2,\dots,s_N)$. For $\mathbf{x}:=(x_1,x_2,\dots,x_N)\in X^N$, put
$$ \det S_n(\mathbf{x}):=\det\big(s_j(x_\ell)\big)_{1\leq j,\ell\leq N}. $$
This is a section of the external tensor product $(\oL^n)^{\boxtimes N}$ over $X^N$. Its value at $\mathbf{x}$ belongs to $\oL^n_{x_1}\otimes\oL^n_{x_2}\otimes\cdots\otimes\oL^n_{x_N}$. We write $|\det S_n(\mathbf{x})|_\fh$ for its norm in the product metric $(\fh_n)^{\boxtimes N}$.

The Bergman kernel is the section
$$ K_N(x,y):=\sum_{1\leq j\leq N}s_j(x)\otimes\overline{s_j(y)} $$
of $\oL^n\boxtimes\overline{\oL^n}$ over $X^2$. For each $w\in X$, choose a local holomorphic frame $e_{n,w}$ of $\oL^n$ near $w$, normalized by $|e_{n,w}(w)|_{\fh_n}=1$. For $1\leq j\leq N$, write $s_j(w)=f_j(w)e_{n,w}(w)$, where $f_j(w)\in\C$ is the scalar coefficient of $s_j(w)$ relative to $e_{n,w}(w)$. Then
$$ K_N(x,y)=\widetilde K_N(x,y)e_{n,x}(x)\otimes\overline{e_{n,y}(y)},\qquad \widetilde K_N(x,y):=\sum_{1\leq j\leq N}f_j(x)\overline{f_j(y)}. $$
We also write $K_N(x,y)$ for the scalar coefficient $\widetilde K_N(x,y)$. In particular, $K_N(y,x)=\overline{K_N(x,y)}$ and $K_N(x,x)=\sum_{1\leq j\leq N}|s_j(x)|_{\fh_n}^2$. For each $w\in X$, we use the same normalized frame value $e_{n,w}(w)$ whenever $w$ appears as a kernel argument. If the chosen frame value at each $w$ is multiplied by $e^{i\theta(w)}$, then $K_N(x,y)$ is multiplied by $e^{-i\theta(x)+i\theta(y)}$. For every permutation $\sigma$ of $\{1,2,\dots,N\}$,
$$ \prod_{1\leq j\leq N}e^{-i\theta(x_j)+i\theta(x_{\sigma(j)})}=\exp\Big(-i\sum_{1\leq j\leq N}\theta(x_j)+i\sum_{1\leq j\leq N}\theta(x_{\sigma(j)})\Big)=1. $$
Thus all the cyclic products and determinants below are independent of the chosen frames.

The \textit{Bergman determinantal point process} associated with $\oL^n$ is given by the probability measure
\begin{equation}\label{kernel-density}
\dd\rho^N(\mathbf{x}):={1\over N!}|\det S_n(\mathbf{x})|_\fh^2\prod_{1\leq j\leq N}\omega^d(x_j)={1\over N!}\det\big(K_N(x_j,x_\ell)\big)_{1\leq j,\ell\leq N}\prod_{1\leq j\leq N}\omega^d(x_j).
\end{equation}

We denote expectation and variance with respect to $\rho^N$ by $\bE$ and $\Var$. For a real function $f$ on $X$, the sum $\sum_{1\leq j\leq N}f(x_j)$ is called a \textit{linear statistic}. Berman \cite{ber-cmp2} studied these processes and proved Gaussian fluctuations for linear statistics of fixed real Lipschitz test functions.

\subsection{The Green energy}
Let $\Delta:=\{(x,x):x\in X\}$ be the diagonal and $\pi:\widehat{X\times X}\to X\times X$ the blow-up along $\Delta$. The map $\pi$ is an isomorphism over $X^2\setminus\Delta$. Over $(x,x)$ its fiber is the space of complex lines in $T_xX$, since the map $(v,w)\mapsto v-w$ identifies the normal space to $\Delta$ with $T_xX$. We write $[\pi^{-1}(\Delta)]$ for the current of integration over the divisor $\pi^{-1}(\Delta)$.

We now recall the logarithmic potential constructed by  Dinh and Sibony \cite{dinh-reg,dinh-sibony-jams,dinh-sibony-jag}. Fix a smooth real closed $(1,1)$-form $\gamma$ cohomologous to $[\pi^{-1}(\Delta)]$ and invariant under the lift of $(x,y)\mapsto(y,x)$. By the $\ddc$-lemma, there is a \textit{quasi-plurisubharmonic function} $\Phi$, which is locally the sum of a plurisubharmonic function and a smooth function, such that
$$ \ddc\Phi=[\pi^{-1}(\Delta)]-\gamma. $$
This $\Phi$ is   symmetric and smooth outside $\pi^{-1}(\Delta)$. We define the \textit{Green function}:
\begin{equation}\label{Green}
G(x,y):=\Phi\big(\pi^{-1}(x,y)\big)\quad\text{for }x\ne y,\qquad G(x,x):=-\infty.
\end{equation}
Let $\bz$ be a holomorphic coordinate chart on $U\subseteq X$. The difference $G(x,y)-\log|\bz(x)-\bz(y)|$ is bounded for distinct $x,y\in U'\Subset U$. Its pullback to the blow-up extends smoothly across $\pi^{-1}(\Delta)$ over $U\times U$, but its limit as $y\to x$ may depend on the complex direction. 

For a configuration $\mathbf{x} \in X^N$ of distinct points, define its \textit{Green energy} by
$$ \Ec_N(\mathbf{x}):=\sum_{1\leq j,k\leq N\atop j\ne k}G(x_j,x_k). $$
This is a second-order U-statistic in which each unordered pair occurs twice. Since $\omega^d$ has no atoms, \eqref{kernel-density} implies that the particles are distinct almost surely. Moreover, $\Ec_N$ has moments of every order.

For fixed $\gamma$, the potential is unique up to an additive constant. Replacing $G$ by $G+c$ adds $cN(N-1)$ to $\Ec_N$ and hence leaves the centered energy unchanged. The choice of $\gamma$, however, can affect the order of the variance.

The importance of the Green function $G$ defined in \eqref{Green} stems from the fact that it provides a global analogue of the classical logarithmic kernel in several complex variables. Indeed, near the diagonal $\Delta$, we have $G(x,y)=\log\dist(x,y)+O(1)$. This logarithmic singularity makes $G$ a natural tool in pluripotential theory for studying the singularities of plurisubharmonic functions and characterizing their Lelong numbers, see \cite{demailly:agbook}. In complex geometry, the regularization of the associated logarithmic potential on the blow-up plays a fundamental role in the construction of kernels approximating the current of integration along the diagonal, with important applications to the regularization and intersection theory of positive closed currents on compact K\"ahler manifolds, as well as the holomorphic dynamics in higher dimensions, see \cite{DNV-adv,dinh-reg,dinh-sibony-jams,dinh-sibony-jag}.

\subsection{Statement of the main theorem}
Recall the well-known Tian--Catlin--Zelditch expansion \cite{cat-ber,tian-jdg,zel-imrn-sze} in the normalization of \eqref{kernel-density}. It defines the smooth real coefficients $\fb_0,\fb_1,\dots,\fb_d$ by the uniform expansion
\begin{equation}\label{berg-dia}
K_N(x,x)=\mathbf V\Big(\sum_{0\leq j\leq d}n^{d-j}\fb_j(x)+O(n^{-1})\Big),\qquad \fb_0:=\mathbf 1.
\end{equation}
 The coefficients are independent of $n$. For $0\leq j\leq d$, put
$$ \fG_j(x):=\int_XG(x,y)\fb_j(y)\,\omega^d(y). $$
Let $\sm$ be the least $j$ for which $\fG_j$ is non-constant. If all these functions are constant, put $\sm:=d+1$. In particular $\sm=0$ exactly when $x\mapsto\int_X G(x,y)\,\omega^d(y)$ is non-constant. Adding $c$ to $G$ changes $\fG_j$ by $c\int_X\fb_j(y)\,\omega^d(y)$ and does not change $\sm$. 

\begin{theorem}\label{thm-main}
Suppose that $d\leq2$ or $2\sm<d+1$. Then, as $N\to\infty$,
$$ {\Ec_N-\bE(\Ec_N)\over\sqrt{\Var(\Ec_N)}}\longrightarrow\mathcal N(0,1)\quad\text{in law}. $$
\end{theorem}

The smooth forms $\gamma$ for which $\fG_0$ is non-constant form an open dense subset of the admissible class in the $\Cc^\infty$ topology. Indeed, one can perturb $G(x,y)$ by $\vep u(x)+\vep u(y)$ with $u$ smooth and non-constant. Thus, the above central limit theorem holds for a generic choice of $\gamma$.

\begin{example}\rm
When   $X$ is a compact Riemann surface, the diagonal is a divisor, so the blow-up is an isomorphism. The usual symmetric Green function $G_\omega$ satisfies
$$ \ddc_yG_\omega(x,y)=\delta_x-\omega,\qquad \int_XG_\omega(x,y)\,\omega(y)=0. $$
Choose $\gamma:=[\Delta]-\ddc G_\omega$.  Then we can take $\Phi=G_\omega$ and  $\fG_0=0$. In this case Theorem~\ref{thm-main} recovers \cite[Theorem~1.1]{wu-clt-1}.
\end{example}

\medskip
\noindent\textbf{Declaration of AI use.} An earlier draft of this manuscript was prepared independently of AI. During revision, the author used ChatGPT to improve the exposition, check calculations, and revise proofs. ChatGPT helped formulate the definition of $g_x$ and $\mathfrak g$, which simplifies the proof of the asymptotic formulas for the expectation and variance. The author takes full responsibility for the content of the manuscript.

\medskip
\noindent\textbf{Funding.}
This work was funded by the National Key R\&D Program of China 2025YFA1018300, the National Natural Science Foundation of China 12601132 and the Basic Research Program of Jiangsu BK20251226.

\section{The Bergman kernel}\label{sec-bergman}

\subsection{Local estimates}
With reference measure $\omega^d$, the projection and trace identities \cite[(3.6)]{wu-clt-1} give, for $x,y\in X$,
\begin{equation}\label{lem-reproducing}
\int_X K_N(x,w)K_N(w,y)\,\omega^d(w)=K_N(x,y),\qquad \int_X K_N(w,w)\,\omega^d(w)=N.
\end{equation}
For $1\leq s\leq N$ and $f\in L^1(X^s,(\omega^d)^{\otimes s})$, the correlation identity \cite[(4.3)]{wu-clt-1} gives
\begin{align}
&\bE\bigg[\sum_{1\leq j_1,\dots,j_s\leq N\atop j_1,\dots,j_s\text{ distinct}}f(x_{j_1},\dots,x_{j_s})\bigg]=\int_{X^s}f(x_1,\dots,x_s)\det\big(K_N(x_h,x_\ell)\big)_{1\leq h,\ell\leq s}\prod_{1\leq p\leq s}\omega^d(x_p).\label{correlations}
\end{align}

We use the scale
$$ \alpha_N:=\pi(d!N)^{1/d}=\pi(d!\mathbf V)^{1/d}n\big(1+O(n^{-1})\big). $$
 At each $x\in X$ choose \textit{normal holomorphic coordinates} $\bz:=(z_1,\dots,z_d)$ satisfying 
$$ \bz(x)=0  \quad\text{and}\quad \omega={i\over2}\sum_{1\leq j,k\leq d}\big(\delta_{jk}+O(|\bz|^2)\big)\,\dd z_j\wedge\dd\overline{z_k}. $$
We choose the coordinates in finitely many smooth local families. Fix $0<r_0<1/4$ smaller than the injectivity radius of $X$ such that every coordinate image contains $\B(0,3r_0)$, the open Euclidean ball in $\C^d$ of radius $3r_0$ centered at the origin. We decrease $r_0$ when necessary. We identify a point $y$ in this chart with its coordinate vector $\by:=\bz(y)$ in local formulas. For $|\by|<2r_0$,
\begin{equation}\label{defn-normal}
\omega^d(y)=\big(1+O(|\by|^2)\big)\,\dd V_{\Euc}(\by),\qquad \dist(x,y)=|\by|\big(1+O(|\by|^2)\big).
\end{equation}
Here $$\dd V_{\Euc}(\bz):=d!\bigwedge_{1\leq j\leq d}({i\over2}\dd z_j\wedge\dd\overline{z_j})$$ is $d!$ times Lebesgue measure on $\R^{2d}$. 
For a vector $\bv$ in $\R^m$ or $\C^m$, write $\bv=(v_1,\dots,v_m)$, where $v_j$ is its $j$-th coordinate. For $\bu,\bv\in\C^d$, put
$$ \bu\cdot\bv:=\sum_{1\leq j\leq d}u_jv_j,\qquad \bu\cdot\overline{\bv}:=\sum_{1\leq j\leq d}u_j\overline{v_j},\qquad |\bu|^2:=\bu\cdot\overline{\bu}. $$

The diagonal expansion of $K_N(x,x)$ was given in \eqref{berg-dia}.
For the off-diagonal expansion, in the normal coordinate at $x$, use the unitary frame obtained by normalizing the $n$-th tensor power of a holomorphic $K$-frame of order three. The following proposition follows from the off-diagonal expansion of Shiffman--Zelditch \cite[Theorem~2.4(i)]{shi-zel-gafa} and the vanishing of the coefficient of $n^{-1/2}$ proved by Lu--Shiffman \cite[Lemma~3.6]{lu-shi-jga}  (see also \cite[Proposition~3.4]{wu-clt-1}).

\begin{proposition}\label{bergman-formula}
For each fixed $b>0$ and $|\bu|,|\bv|\leq b\sqrt{\log N}$, we have, uniformly in $x$,
\[ K_N(\alpha_N^{-1/2}\bu,\alpha_N^{-1/2}\bv)=Ne^{-(|\bu|^2+|\bv|^2-2\bu\cdot\overline{\bv})/2}\Big(1+O_b\big(\alpha_N^{-1}(1+|\bu|^{10}+|\bv|^{10})\big)\Big). \]
\[ |K_N(\alpha_N^{-1/2}\bu,\alpha_N^{-1/2}\bv)|^2=N^2e^{-|\bu-\bv|^2}\Big(1+O_b\big(\alpha_N^{-1}(1+|\bu|^{10}+|\bv|^{10})\big)\Big). \]
\end{proposition}

By \cite[Theorem~2.4(ii)]{shi-zel-gafa}, for each $a>0$ there is $b>0$ such that
\begin{equation}\label{lem-exp}
|K_N(x,y)|\lesssim_a N^{-a}\quad\text{if }\dist(x,y)\geq b\sqrt{\log N\over \alpha_N}.
\end{equation}
  Berman \cite[Theorem~5.7]{ber-cmp2} gives constants $c,C>0$ such that
\begin{equation}\label{lem-globalber}
|K_N(x,y)|\leq CN e^{-c\sqrt{\alpha_N}\,\dist(x,y)}\quad\text{for all }x,y\in X.
\end{equation}

\subsection{Gaussian integrals}
For $z\in\C$ with $\Re z>0$ the Gamma function and its logarithmic derivative are given by
$$ \Gamma(z):=\int_0^\infty s^{z-1}e^{-s}\,\dd s,\qquad \psi(z):={\Gamma'(z)\over\Gamma(z)}. $$
 
For $1\leq\ell\leq3$, write $\boldsym{U}:=(\bu_1,\dots,\bu_\ell)\in(\C^d)^\ell$, $|\boldsym{U}|^2:=\sum_{1\leq j\leq\ell}|\bu_j|^2$ and $\bu_0:=\bu_{\ell+1}:=0$. We take an empty sum to be zero and an empty product to be one. Put
\[ \mathfrak Q_\ell(\boldsym{U}):=\sum_{1\leq j\leq\ell}|\bu_j|^2-\sum_{1\leq j<\ell}\bu_j\cdot\overline{\bu_{j+1}},\qquad \dd\Lambda_\ell(\boldsym{U}):={e^{-\mathfrak Q_\ell(\boldsym{U})}\over(d!\pi^d)^\ell}\prod_{1\leq j\leq\ell}\dd V_{\Euc}(\bu_j). \]
The measure $\Lambda_1$ is positive. For $\ell=2,3$ the density is complex, and $|\Lambda_\ell|$ denotes its total variation, obtained by taking the modulus of the density. Let $\Sb^{2d-1}:=\{\boldsym{\xi}\in\C^d:|\boldsym{\xi}|=1\}$ and let $\dd S$ be its Euclidean surface measure. Polar coordinates are given by $\bu=r\boldsym{\xi}$, $r>0$, $\boldsym{\xi}\in\Sb^{2d-1}$, and  we have
\begin{equation}\label{polar}
\dd V_{\Euc}(\bu)=d!r^{2d-1}\,\dd r\,\dd S(\boldsym{\xi}),\qquad \int_{\Sb^{2d-1}}\dd S(\boldsym{\xi})={2\pi^d\over\Gamma(d)}.
\end{equation}
Thus $\Lambda_1$ has total mass one. Write $u_j=p_{2j-1}+ip_{2j}$ with $p_{2j-1},p_{2j}\in\R$ for $1\leq j\leq d$. Under $\Lambda_1$ the $2d$ real coordinates are independent with density $\pi^{-1/2}e^{-s^2}$ on $\R$. The first moment is zero by oddness. Using that
${1\over\sqrt\pi}\int_{\R}s^2e^{-s^2}\,\dd s=1/2$, we have
\begin{equation}\label{gaussian-second}
\int_{\C^d}p_jp_k\,\dd\Lambda_1(\bu)={1\over2}\delta_{jk}\quad(1\leq j,k\leq2d).
\end{equation}
Substituting $s=r^2$ in \eqref{polar} gives, for $j=0,1,2$,
\begin{align*}
\int_{\C^d}(\log|\bu|)^j\,\dd\Lambda_1(\bu)&={1\over2^j\Gamma(d)}\int_0^\infty(\log s)^j e^{-s}s^{d-1}\,\dd s={\Gamma^{(j)}(d)\over2^j\Gamma(d)}.
\end{align*}
The last two values are $\psi(d)/2$ and $(\psi(d)^2+\psi'(d))/4$.

\begin{lemma}\label{lem-ywlog}
For $1\leq\ell\leq3$, every $a\geq0$ and every $q\geq1$, we have
$$ \int_{(\C^d)^\ell}e^{|\boldsym{U}|^2/(4\ell^2)}(1+|\boldsym{U}|^a)\Big(1+\sum_{0\leq k<j\leq\ell}\big|\log|\bu_j-\bu_k|\big|^q\Big)\,\dd|\Lambda_\ell|(\boldsym{U})<\infty. $$
\end{lemma}

\begin{proof}
Since $\bu_0=\bu_{\ell+1}=0$, expanding the squares gives
\begin{align*}
{1\over2}\sum_{0\leq j\leq\ell}|\bu_{j+1}-\bu_j|^2&={1\over2}\sum_{0\leq j\leq\ell}(|\bu_{j+1}|^2+|\bu_j|^2)-\sum_{0\leq j\leq\ell}\Re(\bu_j\cdot\overline{\bu_{j+1}})\\
&=\sum_{1\leq j\leq\ell}|\bu_j|^2-\Re\Big(\sum_{1\leq j<\ell}\bu_j\cdot\overline{\bu_{j+1}}\Big)=\Re\mathfrak Q_\ell(\boldsym{U}).
\end{align*}
For each $1\leq k\leq\ell$, by the Cauchy--Schwarz inequality,
$$ |\bu_k|^2=\Big|\sum_{0\leq j<k}(\bu_{j+1}-\bu_j)\Big|^2\leq k\sum_{0\leq j<k}|\bu_{j+1}-\bu_j|^2\leq2\ell\Re\mathfrak Q_\ell(\boldsym{U}). $$
Summing in $k$ yields $|\boldsym{U}|^2\leq2\ell^2\Re\mathfrak Q_\ell(\boldsym{U})$.
Consequently, we have
\begin{align*}
\dd|\Lambda_\ell|(\boldsym{U})&={e^{-\Re\mathfrak Q_\ell(\boldsym{U})}\over(d!\pi^d)^\ell}\prod_{1\leq j\leq\ell}\dd V_{\Euc}(\bu_j)\leq{e^{-|\boldsym{U}|^2/(2\ell^2)}\over(d!\pi^d)^\ell}\prod_{1\leq j\leq\ell}\dd V_{\Euc}(\bu_j).
\end{align*}
The weight in the assertion leaves a bound $C_{a,\ell}e^{-|\boldsym{U}|^2/(8\ell^2)}$ for the density before the logarithms. For each pair replace $\bu_j$ by $\bv:=\bu_j-\bu_k$. The real Jacobian is one and $|\bv|^2+\sum_{1\leq s\leq\ell,\,s\ne j}|\bu_s|^2\leq3|\boldsym{U}|^2$. After integrating the other Gaussian factors, the integral with this logarithm is bounded by a constant times
$$ \int_0^\infty |\log r|^q e^{-r^2/(24\ell^2)}r^{2d-1}\,\dd r<\infty. $$
This proves the lemma.
\end{proof}

Scale $\by=\alpha_N^{-1/2}\bu$. By Proposition~\ref{bergman-formula} and \eqref{defn-normal}, for $|\bu|\leq b\sqrt{\log N}$,
\begin{equation}\label{Komega}
{1\over N}|K_N(x,y)|^2\,\omega^d(y)=\big(1+O_b(\alpha_N^{-1}(1+|\bu|^{10}))\big)\,\dd\Lambda_1(\bu).
\end{equation}

\begin{lemma}\label{lem-kernel-moments}
Let $P$ be a homogeneous polynomial of degree $m\geq0$ in the real coordinates of $\bu\in\C^d$ with complex coefficients of modulus at most one. Uniformly in $x$ and in such $P$,
$$ {1\over N}\int_{|\by|<r_0}P(\by)|K_N(x,y)|^2\,\omega^d(y)=\alpha_N^{-m/2}\int_{\C^d}P(\bu)\,\dd\Lambda_1(\bu)+O_m(\alpha_N^{-m/2-1}). $$
\end{lemma}

\begin{proof}
Take $a:=m+2$ in \eqref{lem-exp}. Since $\dist(x,y)\geq|\by|/2$ on our coordinate ball, we may choose $b$ sufficiently large depending on $m$ so that $|K_N(x,y)|\lesssim_m N^{-a}$ for $b\sqrt{\log N\over \alpha_N}<|\by|<r_0$. The number of monomials of degree $m$ is bounded in terms of $m$ and $d$, so $|P(\by)|\lesssim_m|\by|^m$. Hence
\begin{align*}
{1\over N}\int_{b\sqrt{\log N\over \alpha_N}<|\by|<r_0}|P(\by)|\,|K_N(x,y)|^2\,\omega^d(y)\lesssim_m N^{-1-2a}\int_{|\by|<r_0}|\by|^m\,\omega^d(y)\\
\lesssim_m N^{-1-2a}\lesssim_m N^{-(m+2)/(2d)}\simeq \alpha_N^{-m/2-1}.
\end{align*}
For $|\by|\leq b\sqrt{\log N\over\alpha_N}$, set $\bu:=\sqrt{\alpha_N}\,\by$. Then $P(\by)=\alpha_N^{-m/2}P(\bu)$. By \eqref{Komega},
\begin{align*}
&\Bigg|{1\over N}\int_{|\by|\leq b\sqrt{\log N\over\alpha_N}}P(\by)|K_N(x,y)|^2\,\omega^d(y)-\alpha_N^{-m/2}\int_{|\bu|\leq b\sqrt{\log N}}P(\bu)\,\dd\Lambda_1(\bu)\Bigg|\\
&\lesssim_m \alpha_N^{-m/2-1}\int_{|\bu|\leq b\sqrt{\log N}}|\bu|^m(1+|\bu|^{10})\,\dd\Lambda_1(\bu)\lesssim_m \alpha_N^{-m/2-1}.
\end{align*}
By Lemma~\ref{lem-ywlog}, the tail satisfies
$$ \Big|\alpha_N^{-m/2}\int_{\{\bu\in\C^d:\,|\bu|>b\sqrt{\log N}\}}P(\bu)\,\dd\Lambda_1(\bu)\Big|\lesssim_m\alpha_N^{-m/2}N^{-b^2/4}. $$
Taking $b$ large gives the assertion.
\end{proof}

\section{The Green function}\label{sec-green}

\subsection{The singularity along the diagonal}
Fix $x\in X$ and the normal coordinates $\bz$ at $x$ from Section~\ref{sec-bergman}. For points $w,y$ in this chart put $\bw:=\bz(w)$ and $\by:=\bz(y)$. We still write $G(\bw,\by)$ for $G(\bz^{-1}(\bw),\bz^{-1}(\by))$. In particular, $G(t\bu,0)$ denotes $G(\bz^{-1}(t\bu),x)$ for $\bu\in\C^d$ and $t\in\R$ with $t\bu$ in the coordinate image.

Write $w_j=p_{2j-1}+ip_{2j}$ and $y_j=q_{2j-1}+iq_{2j}$ for $1\leq j\leq d$, where $\boldsym{p}:=(p_1,p_2,\dots,p_{2d})$ and $\boldsym{q}:=(q_1,q_2,\dots,q_{2d})$ are the two real coordinate vectors.
For multi-indices $\alpha=(\alpha_1,\alpha_2,\dots,\alpha_{2d})$ and $\beta=(\beta_1,\beta_2,\dots,\beta_{2d})$ of nonnegative integers, put $|\alpha|:=\sum_{1\leq j\leq2d}\alpha_j$ and $|\beta|:=\sum_{1\leq j\leq2d}\beta_j$. We write
$$ \partial_p^\alpha:=\prod_{1\leq j\leq2d}\Big({\partial\over\partial p_j}\Big)^{\alpha_j},\qquad \partial_q^\beta:=\prod_{1\leq j\leq2d}\Big({\partial\over\partial q_j}\Big)^{\beta_j}. $$
For $w\ne y$, let $\nabla^2 G(w,y)$ be the mixed real Hessian, viewed as a bilinear form on $T_wX\times T_yX$. In the chosen coordinates its matrix is
$$ \nabla^2 G(\bw,\by):=\Big({\partial^2G\over\partial p_j\partial q_k}(\bw,\by)\Big)_{1\leq j,k\leq2d}. $$
Let $M$ and $M'$ be the matrices in the original and new charts. If $J_w$ and $J_y$ are the Jacobians from the new real coordinates to the original ones at $w$ and $y$, the chain rule gives $M'=J_w^{\mathsf T}MJ_y$. For coordinate columns $\bu',\bv'$ of tangent vectors at $w,y$ in the new charts, the columns in the original charts are $J_w\bu'$ and $J_y\bv'$. Thus
$$ (\bu')^{\mathsf T}M'\bv'=(\bu')^{\mathsf T}J_w^{\mathsf T}MJ_y\bv'=(J_w\bu')^{\mathsf T}M(J_y\bv'), $$
so the value of the bilinear form on these vectors is independent of the charts.

For orthonormal bases $e_1,e_2,\dots,e_{2d}$ of $T_wX$ and $f_1,f_2,\dots,f_{2d}$ of $T_yX$, let
$$ |\nabla^2G(w,y)|_\omega^2:=\sum_{1\leq j,k\leq2d}|\nabla^2G(w,y)(e_j,f_k)|^2. $$
Orthogonal changes of the two bases preserve this sum.

\begin{proposition}\label{prop-g-normal}
For $|\bw|,|\by|<2r_0$ and $\bw\ne\by$ define the remainder $\varrho(\bw,\by)$ by
\begin{equation}\label{decom-green}
G(\bw,\by)=\log|\bw-\by|+\varrho(\bw,\by).
\end{equation}
Then $\varrho\circ\pi$ extends smoothly across $\pi^{-1}(\Delta)$. In particular, $G(w,y)=\log\dist(w,y)+O(1)$ on $X^2\setminus\Delta$. For multi-indices $\alpha,\beta$ with $1\leq |\alpha|+|\beta|\leq4$,
\begin{equation}\label{grad-g}
|\partial_p^\alpha\partial_q^\beta G(\bw,\by)|\lesssim\dist(w,y)^{-|\alpha|-|\beta|}.
\end{equation}
When $d=1$, $\varrho$ extends smoothly across the diagonal itself.
\end{proposition}

\begin{proof}
Write $\boldsym{\zeta}:=\bw-\by$. After permuting the coordinates, we may assume that $|\zeta_1|=\max_{1\leq j\leq d}|\zeta_j|$. Put $\lambda:=\zeta_1$ and $\ba:=\boldsym{\zeta}/\zeta_1$. In this chart of the blow-up, $a_1=1$ and $\pi(\by,\lambda,\ba)=(\by+\lambda\ba,\by)$. The exceptional divisor is given by $\lambda=0$. The Poincar\'e--Lelong formula yields
$$ \ddc(\Phi-\log|\lambda|)=[\pi^{-1}(\Delta)]-\gamma-[\lambda=0]=-\gamma. $$
The smoothness of $\gamma$ implies that $\Phi-\log|\lambda|$ is smooth. Thus
$$ \varrho\circ\pi=\Phi-\log|\lambda|-\log|\ba| $$
extends smoothly, since $1\leq|\ba|\leq\sqrt d$. In a smaller coordinate ball, $\varrho$ is bounded and $|\bw-\by|\simeq\dist(w,y)$, so \eqref{decom-green} gives $G(w,y)=\log\dist(w,y)+O(1)$. A finite cover gives a uniform bound near $\Delta$, and $G(w,y)-\log\dist(w,y)$ is bounded on the compact complement of that neighborhood.

We only need to prove \eqref{grad-g} for $\dist(w,y)$ small since $G$ is smooth off the diagonal. Put $r:=|\boldsym{\zeta}|$ and $\boldsym{\xi}:=\boldsym{\zeta}/r$. For $\bu,\bv\in\C^d$ in a fixed small neighborhood of zero with $|\bu|+|\bv|\leq{1\over2\sqrt d}$, put $\boldsym{\eta}:=\boldsym{\xi}+\bu-\bv$. Since $|\xi_1|\geq{1\over\sqrt d}$, we have
$ |\eta_1| \geq{1\over2\sqrt d}$.
By \eqref{decom-green},
$$ G(\bw+r\bu,\by+r\bv)-\log r=\log|\boldsym{\eta}|+(\varrho\circ\pi)\big(\by+r\bv,r\eta_1,\boldsym{\eta}/\eta_1\big). $$
Since $|\boldsym{\eta}|\leq1+{1\over2\sqrt d}$ and $|\eta_1|\geq{1\over2\sqrt d}$, we have $|\boldsym{\eta}/\eta_1|\leq2\sqrt d+1$. The lift therefore ranges over a compact subset of the chart, containing the points $(\by,0,\boldsym{\eta}/\eta_1)$ at $r=0$.

The lower bound on $|\eta_1|$ bounds the derivatives of the lifted coordinates and $\log|\boldsym{\eta}|$ in the real coordinates of $\bu,\bv$ through order four. Since $\varrho\circ\pi$ is smooth on this compact set, the same derivative bounds hold for the right-hand side.

Fix $\bw,\by$, so $r$ and $\log r$ are constant in $\bu,\bv$. Write $\partial_u^\alpha$ and $\partial_v^\beta$ for derivatives in the real coordinates of $\bu,\bv$, ordered as the $p_j,q_j$ coordinates, respectively. Each differentiation in $\bu$ contributes a factor $r$ through $\bw+r\bu$, and each differentiation in $\bv$ contributes a factor $r$ through $\by+r\bv$. Thus, for $1\leq|\alpha|+|\beta|\leq4$,
\begin{align*}
r^{|\alpha|+|\beta|}|\partial_p^\alpha\partial_q^\beta G(\bw,\by)|
&=r^{|\alpha|}r^{|\beta|}|\partial_p^\alpha\partial_q^\beta G(\bw,\by)|\\
&=\Big|\partial_u^\alpha\partial_v^\beta\big(G(\bw+r\bu,\by+r\bv)-\log r\big)\Big|_{\bu=\bv=0}
\lesssim1.
\end{align*}
This proves \eqref{grad-g} in a common chart. We will also apply it in separate normal charts centered at two different points. If $w,y$ are sufficiently close, we change both coordinates to a common chart, which produces a bounded factor.

 If $d=1$, the blow-up is an isomorphism, which proves the last assertion.
\end{proof}

For $\bu\in\C^d\setminus\{0\}$, let $[\bu]$ be the complex line spanned by $\bu$. The lift of $(t\bu,0)$ tends to $(x,x,[\bu])$ as $t\to0^+$. Hence
\begin{equation}\label{angular-trace}
g_x(\bu):=\lim_{t\to0^+}\big(G(t\bu,0)-\log t\big)=\log|\bu|+(\varrho\circ\pi)(x,x,[\bu]).
\end{equation}
In particular, $g_x$ is smooth off the origin and
\begin{equation}\label{g-scaling}
g_x(\lambda\bu)=\log|\lambda|+g_x(\bu)\quad\text{for }\lambda\in\C\setminus\{0\}.
\end{equation}
Define the spherical average
$$ \mathfrak g(x):={\Gamma(d)\over2\pi^d}\int_{\Sb^{2d-1}}g_x(\boldsym{\xi})\,\dd S(\boldsym{\xi}). $$
Let $\bz$ and $\widetilde{\bz}$ be two normal holomorphic coordinate charts centered at $x$. Define $U:=D(\widetilde{\bz}\circ\bz^{-1})(0)$, the derivative of the coordinate change at the origin. The coordinate change is holomorphic, so $U$ is complex linear. Both charts identify the Hermitian metric induced by $\omega$ at $x$ with the standard Hermitian metric on $\C^d$. Thus $|U\bu|=|\bu|$ for every $\bu\in\C^d$, so $U$ is unitary.

For a fixed $\bu\ne0$, put $\bv:=U\bu$. As $t\to0^+$, Taylor's formula gives $(\widetilde{\bz}\circ\bz^{-1})(t\bu)=t\bv+O(t^2)$. The lift of the old ray $t\bu$ and that of the new ray $t\bv$ therefore have the same limit $(x,x,[\bv])$ in the new coordinates. Also,
$$ \log|t\bv+O(t^2)|-\log t=\log|\bv+O(t)|\longrightarrow\log|\bv|=\log|\bu|. $$
By smoothness of the lifted remainder in the new chart, the two curves give the same limit in \eqref{angular-trace}. Thus the function in the new coordinates is $g_x^{\mathrm{new}}(\bv)=g_x(U^{-1}\bv)$. Since $\dd S$ is unitary invariant, $\mathfrak g(x)$ is independent of the coordinates.

For $d=1$ there is just one complex direction, and $g_x(\bu)=\log|\bu|+\mathfrak g(x)$. For $d\geq2$, $g_x$ need not be constant on the unit sphere.

For a twice differentiable real function $g$ on an open subset of $\R^{2d}$ and a point $\boldsym{p}$ in its domain, define its real Hessian matrix by
$$ D^2g(\boldsym{p}):=\Big({\partial^2g\over\partial p_j\partial p_k}(\boldsym{p})\Big)_{1\leq j,k\leq2d}. $$

For a $\Cc^2$ function $f$ on an open subset of $\R^{2d+2}$, take $\boldsym{p}$ in its domain and $\bu',\bv'\in\R^{2d+2}$. With $s,h\in\R$, define
\[ Df(\boldsym{p})[\bu']:=\Big[{\dd\over\dd s}f(\boldsym{p}+s\bu')\Big]_{s=0} \qquad  D^2f(\boldsym{p})[\bu',\bv']:=\Big[{\partial^2\over\partial s\partial h}f(\boldsym{p}+s\bu'+h\bv')\Big]_{s=h=0}. \]

\begin{proposition}\label{prop-green-scaling}
For $\bu,\bv\in\C^d$ with $\bu\ne\bv$, the function $G(t\bu,t\bv)-\log|t|$ of the real variable $t$ extends smoothly to $t=0$ with value $g_x(\bu-\bv)$. For $|t\bu|,|t\bv|<r_0$ and $t\ne0$,
\begin{equation}\label{green-t-derivatives}
\Big|{\dd^j\over\dd t^j}\varrho(t\bu,t\bv)\Big|\lesssim(|\bu|+|\bv|)^j  \qquad(j=1,2).
\end{equation}
The constants are independent of $|\bu-\bv|$. For each compact subset $K$ of $\{(\bu,\bv):\bu\ne\bv\}$, uniformly in $x$ and $(\bu,\bv)\in K$,
\begin{equation}\label{green-scaled-mixed}
t^2\nabla^2G(t\bu,t\bv)=-D^2g_x(\bu-\bv)+O_K(|t|)\quad\text{as}\quad t\to0.
\end{equation}
\end{proposition}

\begin{proof}
We may assume $|u_1-v_1|=\max_{1\leq j\leq d}|u_j-v_j|$. Let $\ba:=(\bu-\bv)/(u_1-v_1)$. By \eqref{decom-green},
$$ G(t\bu,t\bv)-\log|t|=\log|\bu-\bv|+(\varrho\circ\pi)\big(t\bv,t(u_1-v_1),\ba\big). $$
The lifts of $(t\bu,t\bv)$ and $(t(\bu-\bv),0)$ have coordinates $(t\bv,t(u_1-v_1),\ba)$ and $(0,t(u_1-v_1),\ba)$, respectively. They meet at $(0,0,\ba)$ when $t=0$. Hence the extension has the asserted value by \eqref{angular-trace}.

For fixed $\bu,\bv$ and $t\ne0$, the lift of $(t\bu,t\bv)$ gives $\varrho(t\bu,t\bv)=(\varrho\circ\pi)(t\bv,t(u_1-v_1),\ba)$. The direction $\ba$ is independent of $t$. The first derivative of $(t\bv,t(u_1-v_1))$ is $(\bv,u_1-v_1)$ and its second derivative is zero.

For fixed $\ba$, define the function $$f(\by,\lambda):=(\varrho\circ\pi)(\by,\lambda,\ba).$$ For $Df$ and $D^2f$, identify $\C^d\times\C$ with $\R^{2d+2}$ by listing the real and imaginary parts of each coordinate. The chain rule gives
\begin{align*}
{\dd\over\dd t}\varrho(t\bu,t\bv)&=Df\big(t\bv,t(u_1-v_1)\big)[(\bv,u_1-v_1)],\\
{\dd^2\over\dd t^2}\varrho(t\bu,t\bv)&=D^2f\big(t\bv,t(u_1-v_1)\big)[(\bv,u_1-v_1),(\bv,u_1-v_1)].
\end{align*}
By the choice of the first coordinate, $a_1=1$ and $|\ba|\leq\sqrt d$. The lifted coordinates satisfy
$$ |t\bv|\leq r_0,\qquad |t\bv+t(u_1-v_1)\ba|=|t\bu|\leq r_0,\qquad |t(u_1-v_1)|\leq2r_0. $$
These bounds place the lift in a compact subset of the chart over $\B(0,3r_0)^2$. By Proposition~\ref{prop-g-normal}, the derivatives of $\varrho\circ\pi$ in $(\by,\lambda)$ through order two are uniformly bounded on this compact set. Thus the bounds for $Df$ and $D^2f$ are uniform in $\ba$. Consequently, for $j=1,2$,
\begin{align*}
\Big|{\dd^j\over\dd t^j}\varrho(t\bu,t\bv)\Big|
&\lesssim\big(|\bv|^2+|u_1-v_1|^2\big)^{j/2}
\leq\big(|\bv|+|u_1-v_1|\big)^j\\
&\leq\big(|\bu|+2|\bv|\big)^j
\leq2^j\big(|\bu|+|\bv|\big)^j.
\end{align*}
This proves \eqref{green-t-derivatives} with a constant independent of $|\bu-\bv|$.

For \eqref{green-scaled-mixed} we must also differentiate the direction $\ba$. Define
$$ H(t,\bu,\bv):=\begin{cases}G(t\bu,t\bv)-\log|t|,&t\ne0,\\g_x(\bu-\bv),&t=0.\end{cases} $$
For the compact set $K$ in the statement, put $\delta:=\min_{(\bu,\bv)\in K}|\bu-\bv|>0$. At each point of $K$ we can choose the first coordinate so that $|u_1-v_1|\geq\delta/\sqrt d$. This denominator is at least $\delta/(2\sqrt d)$ in modulus throughout a neighborhood of the point. On this neighborhood the formula for the lift is jointly smooth in $t,\bu,\bv$, even at $t=0$. Finitely many such neighborhoods cover $K$.

For the standard real basis vectors $e_j,e_k$ in $\R^{2d}$, put
$$ H_{jk}(t):={\partial^2\over\partial s\partial h}H(t,\bu+s e_j,\bv+h e_k)\Big|_{s=h=0},\qquad s,h\in\R. $$
For $t\ne0$ each derivative of a scaled argument contributes a factor $t$. At zero the second variable occurs with a minus sign. Thus
\[ H_{jk}(t)=t^2{\partial^2G\over\partial p_j\partial q_k}(t\bu,t\bv)\quad(t\ne0). \]
\[ H_{jk}(0)={\partial^2\over\partial s\partial h}g_x(\bu-\bv+s e_j-h e_k)\Big|_{s=h=0}=-(D^2g_x(\bu-\bv))_{jk}. \]
Since we use finitely many smooth local families of normal charts, the first derivative of $H_{jk}$ in $t$ is bounded uniformly in $x$ and $(\bu,\bv)\in K$ for $|t|$ small. Consequently
$$ |H_{jk}(t)-H_{jk}(0)|\leq |t|\sup_{|u|\leq|t|}|H_{jk}'(u)|\lesssim_K|t|. $$
This proves \eqref{green-scaled-mixed} entry by entry.
\end{proof}

\subsection{Integrability and differences}
\begin{lemma}\label{lem-G-int}
For each real $p\geq1$ and all $x,x'\in X$,
$$ \int_X|G(x,y)|^p\,\omega^d(y)\lesssim_p1,\qquad \int_X|G(x,y)-G(x',y)|\,\omega^d(y)\lesssim\dist(x,x'). $$
\end{lemma}

\begin{proof}
The proof is the same as that of \cite[Lemma~3.1]{wu-clt-1}, using the logarithmic bound in Proposition~\ref{prop-g-normal} and the first-order bound in \eqref{grad-g}. In polar coordinates the radial factor is $r^{2d-1}$, so both radial integrals converge for $d\geq1$.
\end{proof}

For $\{x,x'\}\cap\{y,y'\}=\varnothing$, define
$$ \oG(x,x',y,y'):=G(x,y)-G(x',y)-G(x,y')+G(x',y'). $$
Set $\oG(x,x',y,y'):=0$ on the remaining configurations. We use this convention only for integrals in which the excluded configurations have measure zero.

In this and the next sections, for $x,x',y,y'\in X$, we put
$$ \sr:=\dist(x,y),\qquad \sa:=\dist(x,x'),\qquad \sbb:=\dist(y,y'). $$

\begin{lemma}\label{lem-oG}
If $\sr>2(\sa+\sbb)$, then
$$ |\oG(x,x',y,y')|\lesssim\sa\sbb\sr^{-2}. $$
\end{lemma}

\begin{proof}
The proof is the same as that of \cite[Lemma~3.2]{wu-clt-1}, using the mixed second-derivative bound in \eqref{grad-g}.
\end{proof}

\subsection{Weighted estimates at the Bergman scale}
For each $x\in X, N\in \N$ and $c>0$, define the positive measure 
$$ \dd\mu_{N,x}^c(w):=\alpha_N^d e^{-c\sqrt{\alpha_N}\,\dist(x,w)}\,\omega^d(w). $$
Since $\alpha_N^d=d!\pi^dN$, \eqref{lem-globalber} gives, for some fixed $c,C>0$,
$$ {1\over N}|K_N(x,w)|^2\,\omega^d(w)\leq C\,\dd\mu_{N,x}^c(w). $$
For any $c>0$ and $a\geq0$, geodesic polar coordinates on $\dist(x,w)<r_0$ give, uniformly in $x$,
\begin{align}\label{exponential-int}
\int_X\dist(x,w)^a\,\dd\mu_{N,x}^c(w)&\lesssim_a \alpha_N^d\Big(\int_0^{r_0}r^{2d-1+a}e^{-c\sqrt{\alpha_N}\,r}\,\dd r+e^{-c\sqrt{\alpha_N}\,r_0}\Big)\nonumber\\
&\lesssim_a\alpha_N^{-a/2}\int_0^\infty t^{2d-1+a}e^{-ct}\,\dd t+\alpha_N^d e^{-c\sqrt{\alpha_N}\,r_0}\lesssim_{c,a}\alpha_N^{-a/2}.
\end{align}

We work with the shifted Green function
$$ \tG_N(w,z):=G(w,z)+{1\over2}\log\alpha_N\quad(w\ne z),\qquad \tG_N(w,w):=0. $$

\begin{lemma}\label{lem-weighted-G-log}
Fix $p\geq1$ and $c>0$. Uniformly in $x,y\in X$, we have
\[ \int_X|\tG_N(w,y)|^p\,\dd\mu_{N,x}^c(w)\lesssim_{p,c}1+\log^p(1+\sqrt{\alpha_N}\,\sr)  \]
and
\[ \int_{X^2}|\tG_N(w,z)|^p\,\dd\mu_{N,x}^c(w)\,\dd\mu_{N,y}^c(z)\lesssim_{p,c}1+\log^p(1+\sqrt{\alpha_N}\,\sr). \]
\end{lemma}

\begin{proof}
For $0<\dist(w,y)<\alpha_N^{-1/2}$, Proposition~\ref{prop-g-normal} and the bound $e^{-c\sqrt{\alpha_N}\,\dist(x,w)}\leq1$ give
\begin{align*}
\int_{\dist(w,y)<\alpha_N^{-1/2}}|\tG_N(w,y)|^p\,\dd\mu_{N,x}^c(w)&\lesssim_p \alpha_N^d\int_0^{\alpha_N^{-1/2}}(1+|\log(\sqrt{\alpha_N}\,r)|^p)r^{2d-1}\,\dd r\\
&=\int_0^1(1+|\log t|^p)t^{2d-1}\,\dd t\lesssim_p1.
\end{align*}
For $\dist(w,y)\geq\alpha_N^{-1/2}$, we have $1\leq\sqrt{\alpha_N}\,\dist(w,y)$. Since $\sr=\dist(x,y)$, the triangle inequality gives
\begin{align*}
\sqrt{\alpha_N}\,\dist(w,y)&\leq\sqrt{\alpha_N}\,\sr+\sqrt{\alpha_N}\,\dist(x,w)\\
&\leq 1+\sqrt{\alpha_N}\,\sr+\sqrt{\alpha_N}\,\dist(x,w)+\alpha_N\,\sr\,\dist(x,w)\\
&=(1+\sqrt{\alpha_N}\,\sr)\big(1+\sqrt{\alpha_N}\,\dist(x,w)\big).
\end{align*}
Taking logarithms and applying \eqref{exponential-int} with $a=0,p$, we obtain
\begin{align*}
&\int_{\dist(w,y)\geq\alpha_N^{-1/2}}|\tG_N(w,y)|^p\,\dd\mu_{N,x}^c(w)\\
&\lesssim_p\int_X\Big(1+\log^p(1+\sqrt{\alpha_N}\,\sr)+\alpha_N^{p/2}\dist(x,w)^p\Big)\,\dd\mu_{N,x}^c(w)\\
&\lesssim_{p,c}1+\log^p(1+\sqrt{\alpha_N}\,\sr).
\end{align*}
This proves the first inequality. Apply it with $z$ in place of $y$ and use
$$ 1+\sqrt{\alpha_N}\,\dist(x,z)\leq(1+\sqrt{\alpha_N}\,\sr)\big(1+\sqrt{\alpha_N}\,\dist(y,z)\big). $$
By \eqref{exponential-int} again,
\begin{align*}
&\int_{X^2}|\tG_N(w,z)|^p\,\dd\mu_{N,x}^c(w)\,\dd\mu_{N,y}^c(z) \lesssim_{p,c}\int_X\Big(1+\log^p\big(1+\sqrt{\alpha_N}\,\dist(x,z)\big)\Big)\,\dd\mu_{N,y}^c(z)\\
&\lesssim_{p,c}\int_X\Big(1+\log^p(1+\sqrt{\alpha_N}\,\sr)+\alpha_N^{p/2}\dist(y,z)^p\Big)\,\dd\mu_{N,y}^c(z)\lesssim_{p,c}1+\log^p(1+\sqrt{\alpha_N}\,\sr).
\end{align*}
This proves the second estimate.
\end{proof}

  For  $r\geq0$, let $W(0):=0$ and 
$$ W(r):=\begin{cases} 1+|\log r|,&0<r\leq1,\\r^{-2},&r>1.\end{cases} $$

\begin{lemma}\label{lem-green-distance-factor}
Fix $p\geq1$ and $c>0$. Uniformly in distinct $x,y\in X$, we have
\begin{equation}\label{mixed-moment}
\int_{X^2}|\oG(x,x',y,y')|^p\,\dd\mu_{N,x}^c(x')\,\dd\mu_{N,y}^c(y')\lesssim_{p,c} W(\sqrt{\alpha_N}\,\sr)^p.
\end{equation}
If moreover $\sr\geq\alpha_N^{-1/2}$, then for any $\delta>0$ and $a>0$,
\begin{equation}\label{mixed-tail}
\int_{\sa+\sbb\geq\delta\sr}|\oG(x,x',y,y')|^p\,\dd\mu_{N,x}^c(x')\,\dd\mu_{N,y}^c(y')\lesssim_{p,c,\delta,a}(\sqrt{\alpha_N}\,\sr)^{-a}.
\end{equation}
\end{lemma}

\begin{proof}
For almost every $(x',y')$, the four copies of $(\log\alpha_N)/2$ cancel in the mixed difference. By Lemma~\ref{lem-weighted-G-log} and the bound $|\tG_N(x,y)|\lesssim1+|\log(\sqrt{\alpha_N}\,\sr)|$, we have for all distinct $x,y$
\begin{align}
&\int_{X^2}|\oG(x,x',y,y')|^p\,\dd\mu_{N,x}^c(x')\,\dd\mu_{N,y}^c(y')\nonumber\\
&\lesssim_{p,c}1+|\log(\sqrt{\alpha_N}\,\sr)|^p+\log^p(1+\sqrt{\alpha_N}\,\sr)\lesssim_{p,c}1+|\log(\sqrt{\alpha_N}\,\sr)|^p.\label{mixed-log-bound}
\end{align}
This proves \eqref{mixed-moment} for $0<\sr\leq\alpha_N^{-1/2}$. Suppose now that $\sr\geq\alpha_N^{-1/2}$. The exponential in the product measure factors as
$ e^{-c\sqrt{\alpha_N}\,(\sa+\sbb)}=e^{-(c/2)\sqrt{\alpha_N}\,(\sa+\sbb)}\,e^{-(c/2)\sqrt{\alpha_N}\,(\sa+\sbb)}$.
On $\sa+\sbb\geq\delta\sr$, one factor satisfies
$ e^{-(c/2)\sqrt{\alpha_N}\,(\sa+\sbb)}\leq e^{-(c/2)\sqrt{\alpha_N}\,\delta\sr}$. 
The bound on the right is independent of $x',y'$, so it can be taken outside the integral. The other factor, together with the volume forms and the normalization factors, gives $\dd\mu_{N,x}^{c/2}(x')\,\dd\mu_{N,y}^{c/2}(y')$. Applying \eqref{mixed-log-bound} with $c/2$ in place of $c$, we obtain
\begin{align*}
&\int_{\sa+\sbb\geq\delta\sr}|\oG(x,x',y,y')|^p\,\dd\mu_{N,x}^c(x')\,\dd\mu_{N,y}^c(y')\\
&\leq e^{-c\delta\sqrt{\alpha_N}\,\sr/2}\int_{X^2}|\oG(x,x',y,y')|^p\,\dd\mu_{N,x}^{c/2}(x')\,\dd\mu_{N,y}^{c/2}(y')\\
&\lesssim_{p,c}e^{-c\delta\sqrt{\alpha_N}\,\sr/2}\big(1+\log^p(\sqrt{\alpha_N}\,\sr)\big)\lesssim_{p,c,\delta,a}(\sqrt{\alpha_N}\,\sr)^{-a}.
\end{align*}
This proves \eqref{mixed-tail}.
On $\sa+\sbb<\sr/2$, Lemma~\ref{lem-oG} and \eqref{exponential-int} give
\begin{align*}
&\int_{\sa+\sbb<\sr/2}|\oG(x,x',y,y')|^p\,\dd\mu_{N,x}^c(x')\,\dd\mu_{N,y}^c(y')\\
&\lesssim_p\sr^{-2p}\Big(\int_X\sa^p\,\dd\mu_{N,x}^c(x')\Big)\Big(\int_X\sbb^p\,\dd\mu_{N,y}^c(y')\Big)\lesssim_{p,c}\sr^{-2p}\alpha_N^{-p}=(\sqrt{\alpha_N}\,\sr)^{-2p}.
\end{align*}
Applying \eqref{mixed-tail} with $\delta=1/2$ and $a=2p$ to the complement proves \eqref{mixed-moment} for $\sr\geq\alpha_N^{-1/2}$.
\end{proof}

\begin{lemma}\label{lem-W-integrals}
Assume $N\geq4$. For each real $a\geq1$, uniformly in $x\in X$,
\begin{equation}\label{W-moment}
\Big(\int_X W(\sqrt{\alpha_N}\,\sr)^a\,\omega^d(y)\Big)^{1/a}\lesssim a.
\end{equation}
For $a=1+(\log N)^{-1}$ when $d=1$ and $a=3/2$ when $d\geq2$, uniformly in $x\in X$,
\begin{equation}\label{W-moment-scaled}
\Big(\int_X W(\sqrt{\alpha_N}\,\sr)^a\,\omega^d(y)\Big)^{1/a}\lesssim
\begin{cases}
\alpha_N^{-1}\log N,&d=1,\\
\alpha_N^{-1},&d\geq2.
\end{cases}
\end{equation}
The constants are independent of $a$ and $N$.
\end{lemma}

\begin{proof}
As in \eqref{exponential-int}, use geodesic polar coordinates on $\dist(x,y)<r_0$.
Write $\log^+ t:=\max\{0,\log t\}$ for $t>0$. Since $\alpha_N\geq1$, for $r>0$ and $a\geq1$ we have
$$ W(\sqrt{\alpha_N}\,r)^a\leq\big(1+\log^+(r^{-1})\big)^a\leq a^a(1+r^{-1}), $$
where the second inequality follows from $\max_{t\geq0}(1+t)^ae^{-t}=a^ae^{1-a}\leq a^a$. Thus
\begin{align*}
\int_X W(\sqrt{\alpha_N}\,\sr)^a\,\omega^d(y)
&\leq a^a\int_X(1+\sr^{-1})\,\omega^d(y)\\
&\lesssim a^a\Big(1+r_0^{-1}+\int_0^{r_0}(1+r^{-1})r^{2d-1}\,\dd r\Big)\lesssim a^a.
\end{align*}
The last integral converges since $2d-2\geq0$. Taking $a$-th roots proves \eqref{W-moment}.

Since $W(r)=1-\log r\leq r^{-1}$ for $0<r\leq1$ and $W(r)=r^{-2}$ for $r>1$, we have $W(r)\leq r^{-2}$ for $r>0$. For $d\geq2$, polar integration gives
\begin{align*}
\int_X W(\sqrt{\alpha_N}\,\sr)^{3/2}\,\omega^d(y)
\leq\alpha_N^{-3/2}\int_X\sr^{-3}\,\omega^d(y)\lesssim\alpha_N^{-3/2}\Big(r_0^{-3}+\int_0^{r_0}r^{2d-4}\,\dd r\Big)\lesssim\alpha_N^{-3/2}.
\end{align*}
 Taking the power $2/3$ proves \eqref{W-moment-scaled} for $d\geq2$.

For $d=1$ and $a=1+(\log N)^{-1}$, we have $1<a<2$ since $N\geq4$. For $0<r\leq1$, $W(r)^a\leq r^{-a}\leq r^{-2}$, and for $r>1$, $W(r)^a=r^{-2a}\leq r^{-2}$. Using this bound for $\sr\geq r_0$ and substituting $t=\sqrt{\alpha_N}\,r$ in the radial integral for $\sr<r_0$ gives
\begin{align*}
&\int_X W(\sqrt{\alpha_N}\,\sr)^a\,\omega(y)
\lesssim\alpha_N^{-1}\Big(r_0^{-2}+\int_0^{r_0\sqrt{\alpha_N}}W(t)^a t\,\dd t\Big)\\
&\lesssim\alpha_N^{-1}\Big(r_0^{-2}+\int_0^1 (1+|\log t|)^2 t\,\dd t+\int_1^{\max\{1,r_0\sqrt{\alpha_N}\}}{\dd t\over t}\Big)\lesssim\alpha_N^{-1}\log N.
\end{align*}
 Since $\log N>1$,
\begin{align*}
(\alpha_N^{-1}\log N)^{1/a}
 =\alpha_N^{-1}\log N\Big({\pi N\over\log N}\Big)^{1/(1+\log N)} \leq\alpha_N^{-1}\log N\,(\pi N)^{1/\log N}
\leq e\pi\,\alpha_N^{-1}\log N.
\end{align*}
This proves \eqref{W-moment-scaled} for $d=1$.
\end{proof}

\section{The Bergman average of the Green function}\label{sec-FN}

For $w\ne x$, we define   
\begin{equation}\label{int-FN}
\begin{aligned}
F_N(w,x):&=\int_X G(w,y)|K_N(x,y)|^2\,\omega^d(y)-G(w,x)K_N(x,x)\\
&=\int_X\big(G(w,y)-G(w,x)\big)|K_N(x,y)|^2\,\omega^d(y).
\end{aligned}
\end{equation}
The second equality follows from \eqref{lem-reproducing}.
  Define also
$$ \sF_N:=\int_{X^2}F_N(w,x)F_N(x,w)\,\omega^d(w)\omega^d(x)  $$
 and $$ \oF_N(x,y):={1\over N^2}\int_{X^2}|\oG(x,x',y,y')|^2|K_N(x,x')|^2|K_N(y,y')|^2\,\omega^d(x')\omega^d(y'). $$
 We set $F_N(x,x):=0$ and $\oF_N(x,x):=0$.

\begin{lemma}\label{lem-FN-square}
We have
$$ \sF_N={N^2\over4}\int_{X^2}\oF_N(x,y)\,\omega^d(x)\omega^d(y). $$
\end{lemma}

\begin{proof}
With reference measure $\omega^d$, the identity follows by averaging the product integral in the proof of \cite[Lemma~4.6]{wu-clt-1} successively under $x\leftrightarrow x'$ and $y\leftrightarrow y'$.
\end{proof}

\subsection{Dimension one}
\begin{lemma}\label{lem-diffFxw}
If $d=1$, then $2\sF_N=(\log2)N+O(1)$.
\end{lemma}

\begin{proof}
Let $G_\omega$ be the normalized Green function in the example in the introduction and define, for $w\ne x$,
$$ F_N^\omega(w,x):=\int_X\big(G_\omega(w,y)-G_\omega(w,x)\big)|K_N(x,y)|^2\,\omega(y). $$
We put $F_N^\omega(x,x):=0$. In dimension one, $\deg(\oL)=\int_Xc_1(\oL,\fh)$, so $\omega=c_1(\oL,\fh)/\deg(\oL)$ and $\alpha_N=\pi N$. Thus the inner product, the kernel and the scale in this definition agree with those in \cite{wu-clt-1}. The $L^1$ bound of \cite[Lemma~3.11]{wu-clt-1} and the product integral of \cite[Lemma~3.12]{wu-clt-1} give, respectively,
\[ \sup_{x\in X}\int_X|F_N^\omega(w,x)|\,\omega(w)\lesssim1, \quad \int_{X^2}F_N^\omega(w,x)F_N^\omega(x,w)\,\omega(w)\omega(x)={\log2\over2}N+O(1). \]
By Proposition~\ref{prop-g-normal}, $G$ and $G_\omega$ both have the local singularity $\log|\bz(w)-\bz(y)|$ with smooth remainders. Hence their difference $R:=G-G_\omega$ extends smoothly to $X^2$. In the chart at $x$, uniformly in $w$,
$$ R(w,y)-R(w,x)=P_{w,x}(\by)+O(|\by|^2), $$
where $P_{w,x}$ is a real linear form with bounded coefficients. Since $P_{w,x}$ is odd and $\Lambda_1$ is invariant under $\bu\mapsto-\bu$, we have
$\int_{\C}P_{w,x}(\bu)\,\dd\Lambda_1(\bu)=0$.
Lemma~\ref{lem-kernel-moments} with $m=1,2$ and \eqref{lem-globalber} outside the coordinate ball give, for $w\ne x$,
\begin{align*}
|F_N(w,x)-F_N^\omega(w,x)|&=\Big|\int_X\big(R(w,y)-R(w,x)\big)|K_N(x,y)|^2\,\omega(y)\Big|\\
&\lesssim N(\alpha_N^{-3/2}+\alpha_N^{-1})+N^2 e^{-c\sqrt{\alpha_N}}\lesssim1.
\end{align*}
Expanding the product, we obtain
\begin{align*}
&\Big|\sF_N-\int_{X^2}F_N^\omega(w,x)F_N^\omega(x,w)\,\omega(w)\omega(x)\Big|\\
&\lesssim\int_{X^2}\big(|F_N^\omega(w,x)|+|F_N^\omega(x,w)|+1\big)\,\omega(w)\omega(x)\lesssim1.
\end{align*}
The two estimates from \cite{wu-clt-1} now give the assertion.
\end{proof}

\subsection{The mixed Hessian away from the diagonal}
 By \eqref{lem-globalber} and \eqref{mixed-moment} with $p=2$, for some $c>0$,
\begin{align}\label{Fnless}
\oF_N(x,y)&={1\over N^2}\int_{X^2}|\oG(x,x',y,y')|^2|K_N(x,x')|^2|K_N(y,y')|^2\,\omega^d(x')\omega^d(y')\nonumber\\
&\lesssim\int_{X^2}|\oG(x,x',y,y')|^2\,\dd\mu_{N,x}^c(x')\,\dd\mu_{N,y}^c(y')\lesssim W(\sqrt{\alpha_N}\,\sr)^2.
\end{align}

\begin{lemma}\label{lem-QN-large}
Uniformly for $\sr\geq \alpha_N^{-1/2}$,
$$ \oF_N(x,y)={1\over4\alpha_N^2}|\nabla^2G(x,y)|_\omega^2+O(\alpha_N^{-3}\sr^{-6}). $$
\end{lemma}

\begin{proof}
Use separate normal coordinates at $x$ and $y$, and denote the coordinate vectors of $x',y'$ by $\bx',\by'$, respectively. Take $\delta>0$  small so that $\sa+\sbb<\delta\sr$ implies $|\bx'|,|\by'|<r_0$ and the points with coordinates $t\bx',u\by'$ are at distance at least $\sr/2$ for $0\leq t,u\leq1$. This is possible by \eqref{defn-normal} and compactness. Applying \eqref{mixed-tail} with $p=2$ and $a=6$, we get
\begin{align*}
&{1\over N^2}\int_{\sa+\sbb\geq\delta\sr}|\oG(x,x',y,y')|^2|K_N(x,x')|^2|K_N(y,y')|^2\,\omega^d(x')\omega^d(y')\\
&\lesssim\int_{\sa+\sbb\geq\delta\sr}|\oG(x,x',y,y')|^2\,\dd\mu_{N,x}^c(x')\,\dd\mu_{N,y}^c(y')\lesssim\alpha_N^{-3}\sr^{-6}.
\end{align*}

To distinguish the two coordinate origins, denote the normal coordinate maps at $x$ and $y$ by $\bz_x$ and $\bz_y$ and put
$$ G_{x,y}(\bu,\bv):=G\big(\bz_x^{-1}(\bu),\bz_y^{-1}(\bv)\big). $$
In particular, $G_{x,y}(0,0)=G(x,y)$ is finite. Let $\boldsym{p},\boldsym{q}$ be the real coordinate vectors of $\bx',\by'$. For multi-indices $\alpha,\beta$ write $\boldsym{p}^\alpha:=\prod_{1\leq j\leq2d}p_j^{\alpha_j}$ and $\alpha!:=\prod_{1\leq j\leq2d}\alpha_j!$, and analogously for $\boldsym{q}^\beta$ and $\beta!$. Define
\[ M_{jk}:={\partial^2G_{x,y}\over\partial p_j\partial q_k}(0,0),\qquad P(\bx',\by'):=\sum_{1\leq j,k\leq2d}M_{jk}p_jq_k,  \]
\[ P_3(\bx',\by'):=\sum_{|\alpha|+|\beta|=3\atop |\alpha|,|\beta|\geq1}{\partial_p^\alpha\partial_q^\beta G_{x,y}(0,0)\over\alpha!\beta!}\boldsym{p}^\alpha\boldsym{q}^\beta. \]
For $\sa+\sbb<\delta\sr$, we apply Taylor's formula through degree three at $(0,0)$ to the four terms
$$ \oG(x,x',y,y')=G_{x,y}(0,0)-G_{x,y}(\bx',0)-G_{x,y}(0,\by')+G_{x,y}(\bx',\by'). $$
The constant coefficient is multiplied by $1-1-1+1=0$. Each term of positive degree depending only on $\boldsym{p}$ cancels between the second and fourth terms. Those depending only on $\boldsym{q}$ cancel between the third and fourth terms. The remaining terms have bidegrees $(1,1),(2,1)$ and $(1,2)$ and hence give precisely $P+P_3$.

The points on the Taylor segments have distance at least $\sr/2$. By \eqref{grad-g}, all fourth derivatives along these segments are $O(\sr^{-4})$ in the two charts. Since $|\bx'|+|\by'|\lesssim\sa+\sbb$, we obtain
$$ \oG(x,x',y,y')=P(\bx',\by')+P_3(\bx',\by')+O\big(\sr^{-4}(\sa+\sbb)^4\big). $$
The same derivative estimate bounds the coefficients of $P$ and $P_3$ by $C\sr^{-2}$ and $C\sr^{-3}$, respectively. It follows that
$$ |\oG(x,x',y,y')|^2=P(\bx',\by')^2+2P(\bx',\by')P_3(\bx',\by')+O\big(\sr^{-6}(\sa+\sbb)^6\big). $$
Indeed, $P_3^2$ and the product of $P$ with the remainder have this bound, and $\sa+\sbb\leq\delta\sr$ gives the same bound for the higher powers. By \eqref{lem-globalber} and \eqref{exponential-int} with $a=0,6$, the integrated remainder is bounded by a constant times
\begin{align*}
&{\sr^{-6}\over N^2}\int_{X^2}(\sa+\sbb)^6|K_N(x,x')|^2|K_N(y,y')|^2\,\omega^d(x')\omega^d(y')\\
&\lesssim\sr^{-6}\int_{X^2}(\sa^6+\sbb^6)\,\dd\mu_{N,x}^c(x')\,\dd\mu_{N,y}^c(y')\lesssim\alpha_N^{-3}\sr^{-6}.
\end{align*}
We may integrate both polynomials over the full product of coordinate balls $|\bx'|,|\by'|<r_0$. Indeed, for $j=4,5$ the additional contribution is bounded by a constant times
\begin{align*}
&{\sr^{-j}\over N^2}\int_{\sa+\sbb\geq\delta\sr}(\sa+\sbb)^j|K_N(x,x')|^2|K_N(y,y')|^2\,\omega^d(x')\omega^d(y')\\
&\leq{\delta^{j-6}\sr^{-6}\over N^2}\int_{X^2}(\sa+\sbb)^6|K_N(x,x')|^2|K_N(y,y')|^2\,\omega^d(x')\omega^d(y')\lesssim\alpha_N^{-3}\sr^{-6}.
\end{align*}

We now integrate the monomials of $P^2$ and $PP_3$. For $|\alpha|+|\beta|=j$, put $\bu:=\sqrt{\alpha_N}\,\bx'$ and $\bv:=\sqrt{\alpha_N}\,\by'$ and denote their real vectors by $\boldsym{u}_{\R},\boldsym{v}_{\R}$. By Fubini's theorem and Lemma~\ref{lem-kernel-moments},
\begin{align*}
&{1\over N^2}\int_{|\bx'|,|\by'|<r_0}\boldsym{p}^{\alpha}\boldsym{q}^{\beta}|K_N(x,x')|^2|K_N(y,y')|^2\,\omega^d(x')\omega^d(y')\\
&=\Big({1\over N}\int_{|\bx'|<r_0}\boldsym{p}^\alpha|K_N(x,x')|^2\,\omega^d(x')\Big)\Big({1\over N}\int_{|\by'|<r_0}\boldsym{q}^\beta|K_N(y,y')|^2\,\omega^d(y')\Big)\\
&=\alpha_N^{-j/2}\Big(\int_{\C^d}\boldsym{u}_{\R}^\alpha\,\dd\Lambda_1(\bu)+O_j(\alpha_N^{-1})\Big)\Big(\int_{\C^d}\boldsym{v}_{\R}^\beta\,\dd\Lambda_1(\bv)+O_j(\alpha_N^{-1})\Big)\\
&=\alpha_N^{-j/2}\int_{(\C^d)^2}\boldsym{u}_{\R}^\alpha\boldsym{v}_{\R}^\beta\,\dd\Lambda_1(\bu)\,\dd\Lambda_1(\bv)+O_j(\alpha_N^{-j/2-1}).
\end{align*}
For $P^2$ we have $j=4$ and coefficients $O(\sr^{-4})$. For $PP_3$ we have $j=5$ and coefficients $O(\sr^{-5})$. Its Gaussian integral vanishes because the substitution $(\bu,\bv)\mapsto(-\bu,-\bv)$ preserves the measure and changes the sign of this polynomial. Thus the degree-five term contributes only $O(\alpha_N^{-7/2}\sr^{-5})$. This cancellation concerns the Gaussian term, not the original kernel measures. Combining the estimates gives
\begin{align*}
\oF_N(x,y)&=\alpha_N^{-2}\int_{(\C^d)^2}P(\bu,\bv)^2\,\dd\Lambda_1(\bu)\,\dd\Lambda_1(\bv)+O(\alpha_N^{-3}\sr^{-4}+\alpha_N^{-7/2}\sr^{-5}+\alpha_N^{-3}\sr^{-6})\\
&=\alpha_N^{-2}\int_{(\C^d)^2}P(\bu,\bv)^2\,\dd\Lambda_1(\bu)\,\dd\Lambda_1(\bv)+O(\alpha_N^{-3}\sr^{-6}),
\end{align*}
since $\sr\leq\diam(X):=\sup_{x,y\in X}\dist(x,y)<\infty$ and $\alpha_N\geq1$. Using \eqref{gaussian-second} in each variable gives
\begin{align*}
&\int_{(\C^d)^2}P(\bu,\bv)^2\,\dd\Lambda_1(\bu)\,\dd\Lambda_1(\bv)\\
&=\sum_{1\leq j,k,s,t\leq2d}M_{jk}M_{st}\Big(\int_{\C^d}(\boldsym{u}_{\R})_j(\boldsym{u}_{\R})_s\,\dd\Lambda_1(\bu)\Big)\Big(\int_{\C^d}(\boldsym{v}_{\R})_k(\boldsym{v}_{\R})_t\,\dd\Lambda_1(\bv)\Big)\\
&={1\over4}\sum_{1\leq j,k\leq2d}M_{jk}^2={1\over4}|\nabla^2G(x,y)|_\omega^2.
\end{align*}
The two bases are orthonormal at $x$ and $y$, respectively. Substituting this Gaussian integral into the expression for $\oF_N$ proves the lemma.
\end{proof}

\subsection{Integration in dimensions at least two}
For the real Hessian matrix $D^2g(\boldsym{p})$, put
$$ |D^2g(\boldsym{p})|^2:=\sum_{1\leq j,k\leq2d}\big|(D^2g(\boldsym{p}))_{jk}\big|^2. $$
For $d=2$, define
\begin{equation}\label{angular-constant}
\sC_\gamma:={1\over32\pi^2}\int_X\int_{\Sb^3}|D^2g_x(\boldsym{\xi})|^2\,\dd S(\boldsym{\xi})\,\omega^2(x).
\end{equation}
For $d\geq3$, define
\begin{equation}\label{B-constant}
\sB:={1\over8\pi^2(d!)^{2/d}}\int_{X^2\setminus\Delta}|\nabla^2G(x,y)|_\omega^2\,\omega^d(x)\omega^d(y).
\end{equation}
For a change from normal coordinates $\bz$ to $\widetilde{\bz}$ at $x$, let $U=D(\widetilde{\bz}\circ\bz^{-1})(0)$ as in Section~\ref{sec-green}. Let $A$ be the real orthogonal matrix representing $U^{-1}$. For $\boldsym{\xi}\in\Sb^{2d-1}$ viewed in real coordinates, the chain rule gives
$$ D^2g_x^{\mathrm{new}}(\boldsym{\xi})=A^{\mathsf T}D^2g_x(A\boldsym{\xi})A. $$
Since $A$ is orthogonal, $|D^2g_x^{\mathrm{new}}(\boldsym{\xi})|^2=|D^2g_x(A\boldsym{\xi})|^2$. The change of variables $\boldsym{\eta}:=A\boldsym{\xi}$ preserves $\dd S$, so
$$ \int_{\Sb^{2d-1}}|D^2g_x^{\mathrm{new}}(\boldsym{\xi})|^2\,\dd S(\boldsym{\xi})=\int_{\Sb^{2d-1}}|D^2g_x(\boldsym{\eta})|^2\,\dd S(\boldsym{\eta}). $$
Thus the inner integral is independent of the chart.

\begin{lemma}\label{lem-scaled-hessian}
In normal coordinates centered at $x$, write $\by=r\boldsym{\xi}$, $|\boldsym{\xi}|=1$. Uniformly in $x$ and $\boldsym{\xi}$, as $r\to0^+$,
$$ r^4|\nabla^2G(x,y)|_\omega^2=|D^2g_x(\boldsym{\xi})|^2+O(r),\qquad |D^2g_x(\boldsym{\xi})|\geq1. $$
In particular, $\sC_\gamma\geq1/16$ for $d=2$, and $0<\sB<\infty$ for $d\geq3$.
\end{lemma}

\begin{proof}
Use the same chart for both variables. By \eqref{green-scaled-mixed} and the evenness of $g_x$,
$$ M:=r^2\nabla^2G(0,r\boldsym{\xi})=-D^2g_x(-\boldsym{\xi})+O(r)=-D^2g_x(\boldsym{\xi})+O(r). $$
The estimate is uniform since the pairs $(0,\boldsym{\xi})$ form a compact set off the diagonal. If $B$ is the real metric matrix at $y$, then $B^{-1}=I_{2d}+O(r^2)$. The metric matrix at $x$ is the identity. Hence
$$ r^4|\nabla^2G(x,y)|_\omega^2=\operatorname{tr}(MB^{-1}M^{\mathsf T})=\operatorname{tr}(MM^{\mathsf T})+O(r^2)=|D^2g_x(\boldsym{\xi})|^2+O(r). $$
Differentiating \eqref{g-scaling} twice along $s\boldsym{\xi}$ at $s=1$ gives, with $\boldsym{\xi}$ viewed as a real unit vector,
$$ \boldsym{\xi}^{\mathsf T}D^2g_x(\boldsym{\xi})\boldsym{\xi}={\dd^2\over\dd s^2}\log s\Big|_{s=1}=-1. $$
Thus $|D^2g_x(\boldsym{\xi})|\geq1$. For $d=2$, \eqref{polar} gives $\sC_\gamma\geq2\pi^2/(32\pi^2)=1/16$. For $d\geq3$, the squared norm is positive near the diagonal and its integral there is bounded by a constant times $\int_0^{r_0}r^{2d-5}\,\dd r<\infty$. Smoothness away from the diagonal gives finiteness on the complement.
\end{proof}

\begin{proposition}\label{lem-FN-high}
For $d\geq2$ we have
$$ 2\sF_N=\begin{cases}\sC_\gamma N\log N+O(N),&d=2,\\ \sB N^{2-2/d}+O(N\log N),&d=3,\\ \sB N^{2-2/d}+O(N^{2-3/d}),&d\geq4.\end{cases} $$
\end{proposition}

\begin{proof}
Fix $x$. In geodesic polar coordinates at $x$, the radial variable is $\sr=\dist(x,y)$. By \eqref{Fnless}, the substitution $s:=\sqrt{\alpha_N}\,\sr$ gives
\begin{align*}
N^2\int_{0<\sr<\alpha_N^{-1/2}}\oF_N(x,y)\,\omega^d(y)&\lesssim N^2\int_0^{\alpha_N^{-1/2}}(1+|\log(\sqrt{\alpha_N}\,\sr)|)^2\sr^{2d-1}\,\dd\sr\\
&=N^2\alpha_N^{-d}\int_0^1(1+|\log s|)^2s^{2d-1}\,\dd s\lesssim N.
\end{align*}
On the complement the integrated error in Lemma~\ref{lem-QN-large} satisfies
\begin{align*}
N^2\alpha_N^{-3}\int_{\sr\geq \alpha_N^{-1/2}}\sr^{-6}\,\omega^d(y)&\lesssim N^2\alpha_N^{-3}\Big(1+\int_{\alpha_N^{-1/2}}^{r_0}\sr^{2d-7}\,\dd\sr\Big)\\
&\lesssim\begin{cases}N^2\alpha_N^{-2}\simeq N,&d=2,\\ N^2\alpha_N^{-3}\log\sqrt{\alpha_N}\simeq N\log N,&d=3,\\ N^2\alpha_N^{-3}\simeq N^{2-3/d},&d\geq4.\end{cases}
\end{align*}
These estimates are uniform in $x$. By Lemmas \ref{lem-FN-square} and \ref{lem-QN-large}, the remaining term in $2\sF_N$ is
\begin{equation}\label{F-two-trunc}
{N^2\over8\alpha_N^2}\int_{\sr\geq \alpha_N^{-1/2}}|\nabla^2G(x,y)|_\omega^2\,\omega^d(x)\omega^d(y).
\end{equation}

For $d\geq3$ we can extend the integral in \eqref{F-two-trunc} to $X^2\setminus\Delta$. Indeed, by \eqref{grad-g},
$$ N^2\alpha_N^{-2}\int_{0<\sr<\alpha_N^{-1/2}}|\nabla^2G(x,y)|_\omega^2\,\omega^d(y)\lesssim N^2\alpha_N^{-2}\int_0^{\alpha_N^{-1/2}}\sr^{2d-5}\,\dd\sr\lesssim N^2\alpha_N^{-d}\simeq N. $$
By \eqref{B-constant} the extended expression is $\sB N^{2-2/d}$.

For $d=2$, write $\by=r\boldsym{\xi}$ in the normal chart at $x$, where $r:=|\by|$ and $|\boldsym{\xi}|=1$. By Lemma~\ref{lem-scaled-hessian}, \eqref{defn-normal} and \eqref{polar},
\begin{align*}
|\nabla^2G(x,y)|_\omega^2\,\omega^2(y)&=r^{-4}\big(|D^2g_x(\boldsym{\xi})|^2+O(r)\big)\big(1+O(r^2)\big)2r^3\,\dd r\,\dd S(\boldsym{\xi})\\
&=\Big({2\over r}|D^2g_x(\boldsym{\xi})|^2+O(1)\Big)\,\dd r\,\dd S(\boldsym{\xi}).
\end{align*}
Replacing $\sr\geq \alpha_N^{-1/2}$ by $r\geq \alpha_N^{-1/2}$ in this chart changes the integral by $O(1)$, since the difference is contained in $\alpha_N^{-1/2}/C\leq r\leq C\alpha_N^{-1/2}$ and $\int_{\alpha_N^{-1/2}/C}^{C\alpha_N^{-1/2}}r^{-1}\,\dd r=2\log C$. Off the chart the integral is uniformly bounded. Thus
\begin{align*}
\int_{\sr\geq \alpha_N^{-1/2}}|\nabla^2G(x,y)|_\omega^2\,\omega^2(y)&=2\int_{\Sb^3}|D^2g_x(\boldsym{\xi})|^2\,\dd S(\boldsym{\xi})\int_{\alpha_N^{-1/2}}^{r_0}{\dd r\over r}+O(1)\\
&=\log\alpha_N\int_{\Sb^3}|D^2g_x(\boldsym{\xi})|^2\,\dd S(\boldsym{\xi})+O(1).
\end{align*}
Integrating in $x$ and using $\alpha_N^2=2\pi^2N$ in \eqref{F-two-trunc}, we obtain
$$ 2\sF_N={N^2\over8\alpha_N^2}\,32\pi^2\sC_\gamma\log\alpha_N+O(N)=2\sC_\gamma N\log\alpha_N+O(N)=\sC_\gamma N\log N+O(N). $$
This proves the remaining case.
\end{proof}

\section{Cycle integrals for the Bergman kernel}\label{sec-cycle-integrals}

\subsection{Rescaling a cycle}
Following \cite[(3.7)]{wu-clt-1}, for $\ell\geq0$ and $x_0,\dots,x_\ell\in X$, put $x_{\ell+1}:=x_0$ and define the cyclic product
$$ \oK(x_0,\dots,x_\ell):=\prod_{0\leq j\leq\ell}K_N(x_j,x_{j+1}). $$
By \eqref{lem-reproducing}, integrating one point of a cycle of length at least two against $\omega^d$ gives the cycle on the remaining points in the same order.

We apply the argument of \cite[Proposition~3.8]{wu-clt-1} to the potential on the blow-up. The derivative bound \eqref{green-t-derivatives} allows the two points of a Green factor to approach each other in any complex direction.

\begin{proposition}\label{prop-cycle}
Fix $1\leq\ell\leq3$, $a\in\{1,2\}$ and pairs $(j_s,k_s)$ with $0\leq j_s,k_s\leq\ell$, $j_s\ne k_s$ for $1\leq s\leq a$. Put $x_0:=x$ and $\bu_0:=0$. Uniformly in $x$,
\begin{align}
&\int_{X^\ell}\prod_{1\leq s\leq a}\tG_N(x_{j_s},x_{k_s})\,\oK(x_0,x_1,\dots,x_\ell)\prod_{1\leq j\leq\ell}\omega^d(x_j)\nonumber\\
&=N\int_{(\C^d)^\ell}\prod_{1\leq s\leq a}g_x(\bu_{j_s}-\bu_{k_s})\,\dd\Lambda_\ell(\boldsym{U})+O(N\alpha_N^{-1}).\label{cycle-green-estimate}
\end{align}
\end{proposition}

\begin{proof}
Let $D_N$ be the coordinate ball $|\bz|<b\sqrt{\log N\over \alpha_N}$ at $x$. If any point lies outside $D_N$, two successive points in the cyclic product have distance at least $b\sqrt{\log N\over \alpha_N}/\big(2(\ell+1)\big)$ by \eqref{defn-normal} and the triangle inequality. By \eqref{lem-exp} with exponent $8$ and \eqref{lem-globalber}, the absolute value of the cyclic product is then $O_b(N^{\ell-8})$. Each shifted Green factor has $L^2$ norm $O(1+\log N)$ in the product measure by Lemma~\ref{lem-G-int}. This holds also for a pair containing the fixed point $x$. Hence
\begin{align*}
&\int_{X^\ell\setminus D_N^\ell}\prod_{1\leq s\leq a}|\tG_N(x_{j_s},x_{k_s})|\,|\oK(x_0,x_1,\dots,x_\ell)|\prod_{1\leq j\leq\ell}\omega^d(x_j)\lesssim_b N^{\ell-8}(1+\log N)^a
\end{align*}
by Cauchy--Schwarz, even when the two pairs coincide.

In $D_N^\ell$, write $\bz(x_j)=\alpha_N^{-1/2}\bu_j$ for each $1\leq j\leq\ell$. The new domain is $$\mathbf D_N:=\{\boldsym{U}:\max_{1\leq j\leq\ell}|\bu_j|<b\sqrt{\log N}\}.$$ The Gaussian exponents sum to
$$ -{1\over2}\sum_{0\leq j\leq\ell}\big(|\bu_j|^2+|\bu_{j+1}|^2-2\bu_j\cdot\overline{\bu_{j+1}}\big)=-\mathfrak Q_\ell(\boldsym{U}). $$
The normalization is $N^{\ell+1}\alpha_N^{-d\ell}=N/(d!\pi^d)^\ell$. Each relative error in Proposition~\ref{bergman-formula} and \eqref{defn-normal} is $O_b(\alpha_N^{-1}(1+|\boldsym{U}|^{10}))=o(1)$ uniformly on $\mathbf D_N$. Multiplying the $2\ell+1$ factors gives
\begin{equation}\label{cycle-scaling}
\oK(x_0,x_1,\dots,x_\ell)\prod_{1\leq j\leq\ell}\omega^d(x_j)=N\big(1+O_b(\alpha_N^{-1}(1+|\boldsym{U}|^{10}))\big)\,\dd\Lambda_\ell(\boldsym{U}).
\end{equation}

For $\boldsym{U}\in\mathbf D_N$ off the diagonals and real $0<|t|\leq \alpha_N^{-1/2}$,  we put
$$ \mathfrak P(t):=\prod_{1\leq s\leq a}\big(G(t\bu_{j_s},t\bu_{k_s})-\log|t|\big),\qquad \mathfrak P(0):=\prod_{1\leq s\leq a}g_x(\bu_{j_s}-\bu_{k_s}). $$
The expression for $\mathfrak P(0)$ is defined almost everywhere on $(\C^d)^\ell$. By Proposition~\ref{prop-green-scaling} and the product rule, for $|t|\leq \alpha_N^{-1/2}$,
\begin{align*}
|\mathfrak P(t)| \lesssim1+\sum_{0\leq k<j\leq\ell}\log^2|\bu_j-\bu_k|, \qquad
|\mathfrak P''(t)| \lesssim |\boldsym{U}|^2\Big(1+\sum_{0\leq k<j\leq\ell}\log^2|\bu_j-\bu_k|\Big).
\end{align*}
  Thus by Lemma~\ref{lem-ywlog}, the contribution of the error in \eqref{cycle-scaling} is  
$$ \lesssim_b N\alpha_N^{-1}\int_{\mathbf D_N}(1+|\boldsym{U}|^{10})|\mathfrak P(\alpha_N^{-1/2})|\,\dd|\Lambda_\ell|(\boldsym{U})\lesssim_b N\alpha_N^{-1}. $$
 
The substitution $\boldsym{U}\mapsto-\boldsym{U}$ preserves $\mathbf D_N$ and $\Lambda_\ell$ and interchanges $\mathfrak P(\alpha_N^{-1/2})$ and $\mathfrak P(-\alpha_N^{-1/2})$.  Taylor's formula gives
\begin{align*}
 N\Big|\int_{\mathbf D_N}\big(\mathfrak P(\alpha_N^{-1/2})-\mathfrak P(0)\big)\,\dd\Lambda_\ell(\boldsym{U})\Big| &=N\Big|\int_{\mathbf D_N}\Big({\mathfrak P(\alpha_N^{-1/2})+\mathfrak P(-\alpha_N^{-1/2})\over2}-\mathfrak P(0)\Big)\,\dd\Lambda_\ell(\boldsym{U})\Big|\\
 &\leq {N\alpha_N^{-1}\over2}\int_{\mathbf D_N}\sup_{|t|\leq \alpha_N^{-1/2}}|\mathfrak P''(t)|\,\dd|\Lambda_\ell|(\boldsym{U})\lesssim N\alpha_N^{-1}.
\end{align*}

Finally, by \eqref{angular-trace} and Lemma~\ref{lem-ywlog},
\begin{align*}
N\int_{(\C^d)^\ell\setminus\mathbf D_N}|\mathfrak P(0)|\,\dd|\Lambda_\ell|(\boldsym{U})&\leq N^{1-b^2/(4\ell^2)}\int_{(\C^d)^\ell}e^{|\boldsym{U}|^2/(4\ell^2)}|\mathfrak P(0)|\,\dd|\Lambda_\ell|(\boldsym{U})\lesssim N^{-2}
\end{align*}
for $b$ sufficiently large. These estimates prove \eqref{cycle-green-estimate}.
\end{proof}

\begin{lemma}\label{intGK}
Uniformly in $x$,
$$ \int_XG(x,y)|K_N(x,y)|^2\,\omega^d(y)=-{\log\alpha_N\over2}K_N(x,x)+N\Big({\psi(d)\over2}+\mathfrak g(x)\Big)+O(N\alpha_N^{-1}). $$
\end{lemma}

\begin{proof}
By \eqref{g-scaling} and \eqref{polar},
\begin{align*}
\int_{\C^d}g_x(\bu)\,\dd\Lambda_1(\bu)&={1\over\pi^d}\int_0^\infty e^{-r^2}r^{2d-1}\int_{\Sb^{2d-1}}\big(\log r+g_x(\boldsym{\xi})\big)\,\dd S(\boldsym{\xi})\,\dd r\\
&={2\over\Gamma(d)}\int_0^\infty e^{-r^2}r^{2d-1}\big(\log r+\mathfrak g(x)\big)\,\dd r={\psi(d)\over2}+\mathfrak g(x).
\end{align*}
Here we used the logarithmic Gaussian moment in Section~\ref{sec-bergman}. Taking $\ell=a=1$ and $(j_1,k_1)=(1,0)$ in Proposition~\ref{prop-cycle} and expanding $\tG_N$ gives
$$ \int_X\Big(G(x,y)+{\log\alpha_N\over2}\Big)|K_N(x,y)|^2\,\omega^d(y)=N\Big({\psi(d)\over2}+\mathfrak g(x)\Big)+O(N\alpha_N^{-1}). $$
The assertion follows from \eqref{lem-reproducing}.
\end{proof}

\subsection{Three-point and four-point integrals}
For $x\in X$ define the four auxiliary functions
\begin{align*}
H_N(x)&:=\int_{X^2}G(x,y)\big(G(x,w)-G(x,y)\big)\oK(x,y,w)\,\omega^d(y)\omega^d(w),\\
I_N(x)&:=\int_{X^2}\big(G(w,y)-G(w,x)\big)\oK(x,w,y)\,\omega^d(w)\omega^d(y),\\
J_N(x)&:=\int_{X^3}G(x,y)\big(G(w,z)-G(x,w)\big)\oK(x,y,w,z)\,\omega^d(y)\omega^d(w)\omega^d(z),\\
L_N(x)&:=\int_{X^3}G(x,y)\big(G(w,z)-G(x,w)\big)\oK(x,w,y,z)\,\omega^d(y)\omega^d(w)\omega^d(z).
\end{align*}
In $J_N$, the points in each of the pairs $(x,y)$ and $(w,z)$ are consecutive in the cyclic product. In $L_N$, the two points in each pair are two positions apart.

\begin{lemma}\label{lem-IN}
We have $I_N(x)=O(N\alpha_N^{-1})$ uniformly in $x$ and $\int_X I_N(x)\,\omega^d(x)=0$.
\end{lemma}

\begin{proof}
The shift in $\tG_N$ cancels in $G(w,y)-G(w,x)$. By \eqref{cycle-green-estimate} with $(x_1,x_2)=(w,y)$ and the evenness of $g_x$,
$$ I_N(x)=N\int_{(\C^d)^2}\big(g_x(\bu-\bv)-g_x(\bu)\big)\,\dd\Lambda_2(\bu,\bv)+O(N\alpha_N^{-1}). $$
The map $(\bu,\bv)\mapsto(\bu-\bv,\bu)$ has real Jacobian one and preserves $\Lambda_2$, since
$$ |\bu-\bv|^2+|\bu|^2-(\bu-\bv)\cdot\overline{\bu}=|\bu|^2+|\bv|^2-\bu\cdot\overline{\bv}. $$
Thus the two Gaussian integrals cancel. Integrating in $x$ in the first term of $I_N$ and in $y$ in the second, we get by \eqref{lem-reproducing}
\begin{align*}
\int_X I_N(x)\,\omega^d(x)&=\int_{X^2}G(w,y)|K_N(w,y)|^2\,\omega^d(w)\omega^d(y)\\
&\qquad-\int_{X^2}G(w,x)|K_N(w,x)|^2\,\omega^d(w)\omega^d(x)=0.
\end{align*}
This proves both assertions.
\end{proof}

\begin{lemma}\label{lem-cycle-reduction}
Uniformly in $x$,
\[ H_N(x)=O(N),\qquad J_N(x)+{\log\alpha_N\over2}I_N(x)=O(N\alpha_N^{-1}),\qquad L_N(x)=O(N). \]
If $d=1$, then uniformly in $x$,
\[ H_N(x)=-{\pi^2\over24}N+O(1),\qquad L_N(x)+{\log\alpha_N\over2}I_N(x)=-{\pi^2\over48}N+O(1). \]
\end{lemma}

\begin{proof}
Adding $(\log\alpha_N)/2$ to each Green function leaves all differences unchanged. The shift of the first factor in $H_N$ contributes zero because \eqref{lem-reproducing} gives
\begin{align*}
&\int_{X^2}\big(G(x,w)-G(x,y)\big)\oK(x,y,w)\,\omega^d(y)\omega^d(w)\\
&=\int_XG(x,w)|K_N(x,w)|^2\,\omega^d(w)-\int_XG(x,y)|K_N(x,y)|^2\,\omega^d(y)=0.
\end{align*}
For either four-cycle, integration in $y$ gives $\oK(x,w,z)$. The shift of $G(x,y)$ in $J_N$ and $L_N$ therefore adds
$$ {\log\alpha_N\over2}\int_{X^2}\big(G(w,z)-G(x,w)\big)\oK(x,w,z)\,\omega^d(w)\omega^d(z)={\log\alpha_N\over2}I_N(x). $$

Apply \eqref{cycle-green-estimate} to the two products in each shifted integral. Take the scaled variables in the order $(y,w)$, $(y,w,z)$ and $(w,y,z)$, respectively. This gives
\begin{align*}
H_N(x)&=N\int_{(\C^d)^2}g_x(\bu_1)\big(g_x(\bu_2)-g_x(\bu_1)\big)\,\dd\Lambda_2(\boldsym{U})+O(N\alpha_N^{-1}),\\
J_N(x)+{\log\alpha_N\over2}I_N(x)&=N\int_{(\C^d)^3}g_x(\bu_1)\big(g_x(\bu_2-\bu_3)-g_x(\bu_2)\big)\,\dd\Lambda_3(\boldsym{U})+O(N\alpha_N^{-1}),\\
L_N(x)+{\log\alpha_N\over2}I_N(x)&=N\int_{(\C^d)^3}g_x(\bu_2)\big(g_x(\bu_1-\bu_3)-g_x(\bu_1)\big)\,\dd\Lambda_3(\boldsym{U})+O(N\alpha_N^{-1}).
\end{align*}
By \eqref{angular-trace} and Lemma~\ref{lem-ywlog}, each Gaussian integral is absolutely convergent with a uniform bound. Since $(\log\alpha_N)|I_N(x)|\lesssim N\alpha_N^{-1}\log\alpha_N$, the bounds for $H_N$ and $L_N$ follow.

For fixed $\bv\in\C^d$, rotation of $\bu$ by $e^{i\theta}$ preserves both $g_x(\bu)$ and $\Lambda_1$. By the mean value property of the exponential,
\begin{align*}
\int_{\C^d}g_x(\bu)e^{\bu\cdot\overline{\bv}}\,\dd\Lambda_1(\bu)&=\int_{\C^d}g_x(\bu)\Big({1\over2\pi}\int_0^{2\pi}e^{e^{i\theta}\bu\cdot\overline{\bv}}\,\dd\theta\Big)\,\dd\Lambda_1(\bu)\\
&=\int_{\C^d}g_x(\bu)\,\dd\Lambda_1(\bu)={\psi(d)\over2}+\mathfrak g(x).
\end{align*}
The interchange is justified by the integrable bound $C(1+\big|\log|\bu|\big|)e^{(|\bv|^2-|\bu|^2)/2}$ for the absolute density. Integrating the Gaussian expression for $J_N(x)+{\log\alpha_N\over2}I_N(x)$ in $\bu_1$ gives
$$ \Big({\psi(d)\over2}+\mathfrak g(x)\Big)\int_{(\C^d)^2}\big(g_x(\bu_2-\bu_3)-g_x(\bu_2)\big)\,\dd\Lambda_2(\bu_2,\bu_3)=0 $$
by the change of variables in Lemma~\ref{lem-IN}.

When $d=1$, since $\varrho$ in \eqref{decom-green} is smooth by Proposition~\ref{prop-g-normal},
the proofs of \cite[Lemmas~3.13 and~3.15]{wu-clt-1} apply without change.
\end{proof}

Put
$$ \mathsf Q_N:=\int_X\big(2H_N(x)-4J_N(x)-2L_N(x)\big)\,\omega^d(x). $$
By Lemma~\ref{lem-IN}, the two shifts involving $I_N$ have integral zero. For instance, when $d=1$, Lemma~\ref{lem-cycle-reduction} gives
\begin{align*}
\int_XJ_N(x)\,\omega(x)=O(1),\qquad
\int_XL_N(x)\,\omega(x) =-{\pi^2\over48}N+O(1).
\end{align*}
In particular, taking the absolute value of $I_N$ before integrating would lose a factor $\log\alpha_N$. Keeping the exact cancellation gives
$$ \mathsf Q_N=2\Big(-{\pi^2\over24}N\Big)-2\Big(-{\pi^2\over48}N\Big)+O(1). $$
For $d\geq2$, the same two lemmas bound the integrals of $H_N$ and $L_N$ by $O(N)$ and that of $J_N$ by $O(N\alpha_N^{-1})$. Thus
\begin{equation}\label{eq-QN-estimate}
\mathsf Q_N=\begin{cases}
-{\pi^2\over24}N+O(1),&d=1,\\
O(N),&d\geq2.
\end{cases}
\end{equation}

\section{Expectation and variance}\label{sec-exp-var}

\subsection{Expectation}
For $0\leq j\leq d$ define
$$ \fB_j:=\sum_{h,s\geq0\atop h+s=j}\int_{X^2}G(x,y)\fb_h(x)\fb_s(y)\,\omega^d(x)\omega^d(y). $$

\begin{theorem}\label{thm-exp}
As $N\to\infty$,
$$ \bE(\Ec_N)=\mathbf V^2\sum_{0\leq j\leq d}\fB_j n^{2d-j}+{N\over2}\big(\log\alpha_N-\psi(d)\big)-N\int_X\mathfrak g(x)\,\omega^d(x)+O(n^{d-1}). $$
\end{theorem}

\begin{proof}
By \eqref{correlations} with $s=2$,
$$ \bE(\Ec_N)=\int_{X^2}G(x,y)\big(K_N(x,x)K_N(y,y)-|K_N(x,y)|^2\big)\,\omega^d(x)\omega^d(y). $$
In the product of the two diagonal expansions \eqref{berg-dia}, each term containing a remainder is $O(n^{d-1})$, since $K_N(x,x)=O(n^d)$ uniformly in $x$. By Lemma~\ref{lem-G-int},
\begin{align*}
&\int_{X^2}G(x,y)K_N(x,x)K_N(y,y)\,\omega^d(x)\omega^d(y)\\
&=\mathbf V^2\sum_{0\leq h,s\leq d}n^{2d-h-s}\int_{X^2}G(x,y)\fb_h(x)\fb_s(y)\,\omega^d(x)\omega^d(y)+O(n^{d-1})\\
&=\mathbf V^2\sum_{0\leq j\leq d}\fB_j n^{2d-j}+O(n^{d-1}).
\end{align*}
In the last equality we used $2d-h-s\leq d-1$ for $h+s\geq d+1$. By Lemma~\ref{intGK} and the trace identity in \eqref{lem-reproducing},
\begin{align*}
&\int_{X^2}G(x,y)|K_N(x,y)|^2\,\omega^d(x)\omega^d(y)\\
&=-{\log\alpha_N\over2}\int_XK_N(x,x)\,\omega^d(x)+N\int_X\Big({\psi(d)\over2}+\mathfrak g(x)\Big)\,\omega^d(x)+O(N\alpha_N^{-1})\\
&={N\over2}\big(\psi(d)-\log\alpha_N\big)+N\int_X\mathfrak g(x)\,\omega^d(x)+O(n^{d-1}).
\end{align*}
Subtracting the second expression from the first proves the theorem.
\end{proof}

\subsection{Variance}
For a real function $f\in L^2(X,\omega^d)$, define
$$ \fI_N(f):={1\over2}\int_{X^2}\big(f(x)-f(y)\big)^2|K_N(x,y)|^2\,\omega^d(x)\omega^d(y). $$

For $x\in X$, define
\begin{equation}\label{pN}
\fp_N(x):=\int_XG(x,y)K_N(y,y)\,\omega^d(y).
\end{equation}
 Recall the two constants $\sF_N$ given in Section~\ref{sec-FN} and $\mathsf Q_N$ defined in Section~\ref{sec-cycle-integrals}.

\begin{theorem}\label{thm-var}
For $N\geq4$ we have
$$ \Var(\Ec_N)=4\fI_N(\fp_N)+2\sF_N+8\int_X\fp_N(x)I_N(x)\,\omega^d(x)+\mathsf Q_N. $$
\end{theorem}

\begin{proof}
The variance formula follows from \cite[(4.5) and Lemmas~4.4--4.7]{wu-clt-1} with reference measure $\omega^d$.
\end{proof}

\section{Asymptotics of the variance}\label{sec-asy}

Recall from the introduction that $\fG_j(x)=\int_X G(x,y)\fb_j(y)\,\omega^d(y)$ for $0\leq j\leq d$. For a Lipschitz function $f$ on $X$, define its Lipschitz seminorm by
$$ [f]_{\Lip}:=\sup_{x\ne y}{|f(x)-f(y)|\over\dist(x,y)}. $$
By Lemma~\ref{lem-G-int}, for every bounded measurable function $f$ on $X$, we have
\begin{equation}\label{averages-Lip}
\begin{aligned}
\sup_{x\in X}\Big|\int_XG(x,y)f(y)\,\omega^d(y)\Big|&\lesssim\norm{f}_\infty,\\
\Big|\int_X\big(G(x,y)-G(x',y)\big)f(y)\,\omega^d(y)\Big|&\lesssim\norm{f}_\infty\dist(x,x').
\end{aligned}
\end{equation}
Taking $f=\fb_j$ in \eqref{averages-Lip} shows that $\fG_j$ is Lipschitz. Hence it is differentiable almost everywhere in each chart.
At a point of differentiability $x$, take normal holomorphic coordinates $\bz=(z_1,\dots,z_d)$ centered at $x$ and write $z_k=p_{2k-1}+ip_{2k}$ for $1\leq k\leq d$. We denote
$$ |\nabla\fG_j(x)|_\omega^2:=\sum_{1\leq k\leq2d}\Big|{\partial(\fG_j\circ\bz^{-1})\over\partial p_k}(0)\Big|^2 $$
and define
$$ \sA_j:={\mathbf V^{2j/d}\over\pi(d!)^{1/d}}\int_X|\nabla\fG_j(x)|_\omega^2\,\omega^d(x)\qquad(0\leq j\leq d). $$
  Recall $\sC_\gamma$ and $\sB$ from \eqref{angular-constant} and \eqref{B-constant}. We have the following asymptotic for the variance.

\begin{theorem}\label{thm-var-asymptotics}
If $2\sm<d+1$, then
$$ \Var(\Ec_N)=\big(\sA_\sm+o(1)\big)N^{3-(2\sm+1)/d}. $$
If $2\sm\geq d+1$ and $d\leq2$, then
$$ \Var(\Ec_N)=\begin{cases}\big(\log2-{\pi^2\over24}\big)N+O(1),&d=1,\\ \sC_\gamma N\log N+O(N),&d=2.\end{cases} $$
If $2\sm\geq d+1$ and $d\geq3$, then
$$ \Var(\Ec_N)=\begin{cases}\big(\sA_\sm+\sB+o(1)\big)N^{2-2/d},&2\sm=d+1,\\ \big(\sB+o(1)\big)N^{2-2/d},&2\sm>d+1.\end{cases} $$
In each case the leading coefficient is strictly positive.
\end{theorem}

Let
$$ \sG_N:=\mathbf V\sum_{0\leq j<\sm}n^{d-j}\fG_j(x). $$
By the definition of $\sm$, this is independent of $x$. When $\sm=0$ the sum is zero. The remainder in $\fp_N(x)$ obtained by inserting \eqref{berg-dia} truncated at $j=\min\{\sm,d\}$ into \eqref{pN} is
$$ \fR_N(x):=\int_XG(x,y)\Big(K_N(y,y)-\mathbf V\sum_{0\leq j\leq\min\{\sm,d\}}n^{d-j}\fb_j(y)\Big)\,\omega^d(y). $$

\begin{lemma}\label{lem-pN-expansion}
If $\sm\leq d$, then
$$ \fp_N=\sG_N+\mathbf V n^{d-\sm}\fG_\sm+\fR_N,\qquad \norm{\fR_N}_\infty+[\fR_N]_{\Lip}\lesssim n^{d-\sm-1}. $$
If $\sm=d+1$, then
$$ \fp_N=\sG_N+\fR_N,\qquad \norm{\fR_N}_\infty+[\fR_N]_{\Lip}\lesssim n^{-1}. $$
In both cases, we have
\begin{equation}\label{pN-bounds}
\norm{\fp_N-\sG_N}_\infty+[\fp_N]_{\Lip}\lesssim n^{d-\sm},\qquad \Big|\int_X\fp_N(x)I_N(x)\,\omega^d(x)\Big|\lesssim N^{2-(\sm+1)/d}.
\end{equation}
\end{lemma}

\begin{proof}
By \eqref{berg-dia}, uniformly in $y$,
$$ K_N(y,y)-\mathbf V\sum_{0\leq j\leq\min\{\sm,d\}}n^{d-j}\fb_j(y)=\begin{cases}\mathbf V\sum_{\sm<j\leq d}n^{d-j}\fb_j(y)+O(n^{-1}),&\sm\leq d,\\ O(n^{-1}),&\sm=d+1.\end{cases} $$
When $\sm=d$ the sum in the first line is empty. For $\sm<d$ the largest remaining power is $n^{d-\sm-1}$. Applying the two estimates in \eqref{averages-Lip} to this difference gives
\begin{align*}
\norm{\fR_N}_\infty+[\fR_N]_{\Lip}&\lesssim\sup_{y\in X}\Big|K_N(y,y)-\mathbf V\sum_{0\leq j\leq\min\{\sm,d\}}n^{d-j}\fb_j(y)\Big|\lesssim\begin{cases}n^{d-\sm-1},&\sm\leq d,\\n^{-1},&\sm=d+1.\end{cases}
\end{align*}
By \eqref{pN} and the definition of $\fG_j$,
$$ \fp_N(x)-\fR_N(x)=\mathbf V\sum_{0\leq j\leq\min\{\sm,d\}}n^{d-j}\fG_j(x)=\begin{cases}\sG_N+\mathbf V n^{d-\sm}\fG_\sm(x),&\sm\leq d,\\\sG_N,&\sm=d+1.\end{cases} $$
Since $\fG_\sm$ is bounded and Lipschitz when $\sm\leq d$, these identities prove the first bound of \eqref{pN-bounds}.
By Lemma~\ref{lem-IN}, the constant part of $\fp_N$ gives zero after integration against $I_N$. Thus
\begin{align*}
\Big|\int_X\fp_N(x)I_N(x)\,\omega^d(x)\Big|&=\Big|\int_X\big(\fp_N(x)-\sG_N\big)I_N(x)\,\omega^d(x)\Big|\\
&\leq\norm{\fp_N-\sG_N}_\infty\int_X|I_N(x)|\,\omega^d(x)\lesssim n^{d-\sm}N\alpha_N^{-1}\simeq N^{2-(\sm+1)/d}.
\end{align*}
This proves \eqref{pN-bounds}.
\end{proof}

\begin{lemma}\label{lem-I-lipschitz}
For every real Lipschitz function $f$ on $X$, we have
\[ \fI_N(f)\lesssim N\alpha_N^{-1}[f]_{\Lip}^2 \quad\text{and}\quad\lim_{N\to\infty}{\alpha_N\over N}\fI_N(f)={1\over4}\int_X|\nabla f(x)|_\omega^2\,\omega^d(x). \]
\end{lemma}

\begin{proof}
The first estimate follows from \cite[Theorem~5.7]{ber-cmp2} and \eqref{exponential-int} with $a=2$, using $|f(x)-f(y)|\leq[f]_{\Lip}\dist(x,y)$.
The variance formula and asymptotic in \cite[Theorem~1.5 and Lemma~6.2(ii)]{ber-cmp2} apply with reference volume $\omega^d$.
\end{proof}

\begin{lemma}\label{lem-pN-variance-terms}
If $\sm\leq d$, then $\sA_\sm>0$ and
$$ 4\fI_N(\fp_N)=\big(\sA_\sm+o(1)\big)N^{3-(2\sm+1)/d}. $$
If $\sm=d+1$, then $4\fI_N(\fp_N)=O(N^{1-3/d})$.
\end{lemma}

\begin{proof}
The square root of $\fI_N$ is a seminorm, since it is the $L^2$ norm of $f(x)-f(y)$ for the measure ${1\over2}|K_N(x,y)|^2\omega^d(x)\omega^d(y)$. It vanishes on constants. When $\sm\leq d$, the reverse triangle inequality and Lemmas~\ref{lem-pN-expansion} and~\ref{lem-I-lipschitz} give
\begin{align*}
\Big|\fI_N(\fp_N)^{1/2}-\mathbf V n^{d-\sm}\fI_N(\fG_\sm)^{1/2}\Big|&\leq\fI_N(\fR_N)^{1/2} \lesssim(N\alpha_N^{-1})^{1/2}[\fR_N]_{\Lip}\lesssim (N\alpha_N^{-1})^{1/2}n^{d-\sm-1}.
\end{align*}
Divide by $(N\alpha_N^{-1})^{1/2}\mathbf V n^{d-\sm}$ and apply the limit in Lemma~\ref{lem-I-lipschitz} to the fixed function $\fG_\sm$. Squaring gives
\begin{align*}
4\fI_N(\fp_N)&=N\alpha_N^{-1}\mathbf V^2 n^{2d-2\sm}\Big(\int_X|\nabla\fG_\sm(x)|_\omega^2\,\omega^d(x)+o(1)\Big)=\big(\sA_\sm+o(1)\big)N^{3-(2\sm+1)/d},
\end{align*}
where we used $n^{2d-2\sm}=(N/\mathbf V)^{2-2\sm/d}(1+O(n^{-1}))$. If the gradient integral were zero, the Poincar\'e inequality on the connected compact manifold $X$ would make $\fG_\sm$ constant almost everywhere, hence everywhere by continuity. This contradicts the definition of $\sm$.

For $\sm=d+1$, the same two lemmas give
$$ 4\fI_N(\fp_N)=4\fI_N(\fR_N)\lesssim N\alpha_N^{-1}[\fR_N]_{\Lip}^2\lesssim N\alpha_N^{-1}n^{-2}\simeq N^{1-3/d}. $$
This proves the lemma.
\end{proof}

\begin{proof}[Proof of Theorem~\ref{thm-var-asymptotics}]
By Theorem~\ref{thm-var} and \eqref{pN-bounds},
$$ \Var(\Ec_N)=4\fI_N(\fp_N)+2\sF_N+\mathsf Q_N+O\big(N^{2-(\sm+1)/d}\big). $$
We compare the powers of $N$ in this identity.

\smallskip
\noindent\textbf{Case 1.} Suppose $2\sm<d+1$. Put $\nu:=3-(2\sm+1)/d$. Then $\sm<d$, $\nu>1$ and
$$ \nu-\big(2-(\sm+1)/d\big)=1-\sm/d>0,\qquad \nu-(2-2/d)=(d+1-2\sm)/d>0. $$
By Lemma~\ref{lem-diffFxw}, Proposition~\ref{lem-FN-high} and \eqref{eq-QN-estimate},
$$ {\big|\Var(\Ec_N)-4\fI_N(\fp_N)\big|\over N^\nu}\lesssim N^{2-(\sm+1)/d-\nu}+N^{1-\nu}\log N+N^{2-2/d-\nu}\longrightarrow0. $$
Lemma~\ref{lem-pN-variance-terms} gives the coefficient $\sA_\sm$.

\smallskip
\noindent\textbf{Case 2.} Suppose $2\sm\geq d+1$ and $d\leq2$. Then $\sm\geq d$, so $[\fp_N]_{\Lip}\lesssim1$ by \eqref{pN-bounds}. Lemma~\ref{lem-I-lipschitz} gives $\fI_N(\fp_N)\lesssim N^{1-1/d}$, and $2-(\sm+1)/d\leq1-1/d$. For $d=1$, Lemma~\ref{lem-diffFxw} and \eqref{eq-QN-estimate} give
$$ \Var(\Ec_N)=(\log2)N-{\pi^2\over24}N+O(1)=\Big(\log2-{\pi^2\over24}\Big)N+O(1). $$
For $d=2$, Proposition~\ref{lem-FN-high} and \eqref{eq-QN-estimate} give
$$ \Var(\Ec_N)=\sC_\gamma N\log N+O(N)+O(N^{1/2})=\sC_\gamma N\log N+O(N). $$
Both coefficients are positive since $\log2>1/2>\pi^2/24$ and $\sC_\gamma\geq1/16$.

\smallskip
\noindent\textbf{Case 3.} Suppose $2\sm\geq d+1$ and $d\geq3$. Then $\sm\geq2$, so $2-(\sm+1)/d\leq2-3/d<2-2/d$. Also $1<2-2/d$. Proposition~\ref{lem-FN-high} and \eqref{eq-QN-estimate} thus give
$$ {\Var(\Ec_N)\over N^{2-2/d}}={4\fI_N(\fp_N)\over N^{2-2/d}}+\sB+o(1). $$
If $\sm\leq d$, Lemma~\ref{lem-pN-variance-terms} gives
$$ {4\fI_N(\fp_N)\over N^{2-2/d}}=\big(\sA_\sm+o(1)\big)N^{3-(2\sm+1)/d-(2-2/d)}=\big(\sA_\sm+o(1)\big)N^{(d+1-2\sm)/d}. $$
This tends to $\sA_\sm$ when $2\sm=d+1$ and to zero when $2\sm>d+1$. If $\sm=d+1$, the quotient is $O(N^{-1-1/d})$. Since $\sB>0$ by Lemma~\ref{lem-scaled-hessian}, the proof is complete.
\end{proof}

\section{Central limit theorem}\label{sec-green-limit}

In this section, we will recall the notation of cumulants. See the surveys \cite{han-book,cum-survey} for more background.

We will estimate the higher cumulants of $\Ec_N$ using the partition expansion in \cite[Proposition~6.3]{wu-clt-1}.
Integrating a singleton variable gives a difference of $\fp_N$. For a pair of labels in non-singleton blocks, we obtain a mixed difference of $\tG_N$. We use Lemma~\ref{lem-weighted-G-log} when the two labels lie in the same block and Lemma~\ref{lem-green-distance-factor} when they lie in distinct blocks.   

\subsection{Partitions and cumulants}
For a positive integer $k$, put $[k]:=\{1,\dots,k\}$. A \textit{partition} $\Qc$ of a finite nonempty set $Q$ is a collection of pairwise disjoint nonempty subsets of $Q$ whose union is $Q$. These subsets are the \textit{blocks} of $\Qc$. We write $\oP(Q)$ for the set of all partitions of $Q$, $|\Qc|$ for the number of blocks of $\Qc$ and $\Qc(s)$ for the unique block containing $s\in Q$. In particular, $\{[k]\}$ denotes the partition of $[k]$ consisting of a single block.

For $\Qc_1,\Qc_2\in\oP(Q)$ we write $\Qc_1\leq\Qc_2$ if each block of $\Qc_1$ is contained in a block of $\Qc_2$. We say that $\Qc_1$ refines $\Qc_2$, or that $\Qc_2$ is a coarsening of $\Qc_1$. Their \textit{join} $\Qc_1\vee\Qc_2$ is the least common coarsening. Two elements belong to the same block of the join if one can pass from one to the other by a finite sequence in $Q$ in which consecutive elements lie in a common block of $\Qc_1$ or $\Qc_2$. 
For example, if $\Qc_1=\big\{\{1,2\},\{3\},\{4,5\},\{6\}  \big\}$ and $\Qc_2=\big\{\{1\},\{2,3\},\{4,5\},\{6\}  \big\}$, then $\Qc_1\vee \Qc_2= \big\{\{1,2,3\},\{4,5\},\{6\}  \big\}$.

For a real random variable $Y$ with $\bE|Y|^k<\infty$, define its $k$-th cumulant by
\begin{equation}\label{cumulant-moments}
\kappa_k(Y):=\sum_{\Qc\in\oP([k])}(-1)^{|\Qc|-1}(|\Qc|-1)!\prod_{I\in\Qc}\bE(Y^{|I|}).
\end{equation}
In particular, $\kappa_1(Y)=\bE(Y)$ and $\kappa_2(Y)=\bE(Y^2)-\bE(Y)^2=\Var(Y)$. 
We will use the identity
\begin{equation}\label{cumulant-affine}
\kappa_k(aY+b)=a^k\kappa_k(Y)\quad\text{for }k\geq2,\ a,b\in\R.
\end{equation}

Recall that $\sm$ is the first index of a non-constant function $\fG_j$ in the introduction, with $\sm=d+1$ if there is no such index. The main result of this section is the following.

\begin{theorem}\label{thm-green-energy-cumulants}
For every fixed integer $k\geq3$ and $N\geq2k$,
$$ |\kappa_k(\Ec_N)|\lesssim_k\begin{cases}N^{1+k(1-1/(2d))},&\sm=0,\\ N(\log N)^k,&d=1,\ \sm\geq1,\\ N^{k(1-1/d)+1-(2\sm-1)/d},&d\geq2,\ \sm\geq1,\ 2\sm<d+1,\\ N^{k(1-1/d)},&d\geq2,\ 2\sm\geq d+1.\end{cases} $$
\end{theorem}

\subsection{The expansion over partitions}
Fix integers $k\geq2$ and $N\geq2k$. Recall from Section~\ref{sec-green} that $\tG_N(x,y)=G(x,y)+(\log\alpha_N)/2$ for $x\ne y$ and $\tG_N(x,x)=0$. Since the particles are almost surely distinct,
$$ \widetilde\Ec_N:=\sum_{1\leq j,\ell\leq N}\tG_N(x_j,x_\ell)=\Ec_N+{N(N-1)\over2}\log\alpha_N\quad\text{almost surely}. $$
It follows from \eqref{cumulant-affine} that $\kappa_k(\widetilde\Ec_N)=\kappa_k(\Ec_N)$.

In a product of $k$ Green factors, the two arguments of the $j$-th factor carry the labels $2j-1$ and $2j$. So we put
$$ R_j:=\{2j-1,2j\}\quad(j\in[k]),\qquad \Rc_k:=\{R_1,R_2,\dots,R_k\}. $$

We will only consider the  partitions  $\Fc\in\oP([2k])$ satisfying $\Fc\vee\Rc_k=\{[2k]\}$. If $B$ is a nonempty proper union of blocks of $\Fc$, then some pair $R_j$ has one label in $B$ and one in $[2k]\setminus B$. Indeed, if every pair were contained in one of these two sets, the partition $\{B,[2k]\setminus B\}$ would coarsen both $\Fc$ and $\Rc_k$, contrary to the condition $\Fc\vee\Rc_k=\{[2k]\}$.

Define the index sets
$$ S_\Fc:=\{s\in[2k]:\{s\}\in\Fc\},\qquad T_\Fc:=[2k]\setminus S_\Fc,\qquad J_\Fc:=\{j\in[k]:R_j\subseteq T_\Fc\}. $$
Thus $S_\Fc$ consists of the labels whose blocks are singletons, $T_\Fc$ consists of all other labels, and $J_\Fc$ indexes the pairs with both labels in $T_\Fc$. If both labels of $R_j$ belonged to $S_\Fc$, then $R_j$ would be a block of $\Fc\vee\Rc_k$ distinct from $[2k]$ since $k\geq2$. Consequently each pair contains at most one singleton label, and $\Fc$ has at least one non-singleton block.

For each ordering $F_1,\dots,F_{\mathsf t}$ of the non-singleton blocks of $\Fc$, define the map
$$ \varphi:T_\Fc\to[\mathsf t] \quad\text{by}\quad \varphi(s):=\ell \quad\text{if}\quad  s\in F_\ell. $$
We recall the following lemma from  \cite[Lemma~6.4]{wu-clt-1}.

\begin{lemma}\label{lem-block-order}
After reordering $F_1,\dots,F_{\mathsf t}$, one can choose distinct indices $\se_\ell\in J_\Fc$ for $1\leq\ell<\mathsf t$ such that
$$\varphi(2\se_\ell-1)\ne\varphi(2\se_\ell),\qquad\min\{\varphi(2\se_\ell-1),\varphi(2\se_\ell)\}=\ell. $$
\end{lemma}

Fix an ordering $F_1,\dots,F_{\mathsf t}$ and indices $\se_\ell$ as in Lemma~\ref{lem-block-order}. Put $r_\ell:=|F_\ell|$ for $1\leq\ell\leq\mathsf t$. Each pair outside $J_\Fc$ contains exactly one label of $S_\Fc$, and the blocks $F_\ell$ partition $T_\Fc$ with $r_\ell\geq2$. Together with the $\mathsf t-1$ distinct indices $\se_\ell$, this gives
\begin{equation}\label{block-counts}
|J_\Fc|=k-|S_\Fc|,\qquad \mathsf t-1\leq |J_\Fc|,\qquad 2\mathsf t\leq\sum_{1\leq\ell\leq \mathsf t}r_\ell=2k-|S_\Fc|.
\end{equation}

List the elements of $F_\ell$ as $u_{\ell,1}<u_{\ell,2}<\cdots<u_{\ell,r_\ell}$. Put $u_{\ell,r_\ell+1}:=u_{\ell,1}$ and
$$ \mathbf{x}_{F_\ell}:=(x_{u_{\ell,1}},x_{u_{\ell,2}},\dots,x_{u_{\ell,r_\ell}})  ,\qquad \oK(\mathbf{x}_{F_\ell}):=\prod_{1\leq h\leq r_\ell}K_N(x_{u_{\ell,h}},x_{u_{\ell,h+1}}). $$
 
For each $F_\ell$ we choose a map $\eta_\ell$ whose image omits the first label $u_{\ell,1}$. Put
$$ \mathcal V_\Fc:=\big\{\eta=(\eta_1,\dots,\eta_{\mathsf t}):\eta_\ell:F_\ell\to F_\ell\setminus\{u_{\ell,1}\},\ 1\leq\ell\leq \mathsf t\big\}. $$
For $\eta\in\mathcal V_\Fc$ and $s\in T_\Fc$, put $$v_s:=\eta_{\varphi(s)}(s)$$ so that $v_s\ne u_{\varphi(s),1}$. It is possible that $v_p=v_q$ for distinct $p,q\in T_\Fc$.

For $j\in J_\Fc$, define
\begin{align}
\oG^{[j]}_{\Fc,\eta}:=\tG_N(x_{v_{2j-1}},x_{v_{2j}})&-\tG_N(x_{v_{2j-1}},x_{u_{\varphi(2j),1}}) \nonumber\\
&-\tG_N(x_{u_{\varphi(2j-1),1}},x_{v_{2j}})+\tG_N(x_{u_{\varphi(2j-1),1}},x_{u_{\varphi(2j),1}}).\label{nogj}
\end{align}
For $j\in[k]\setminus J_\Fc$, put $\{p_j\}:=R_j\cap T_\Fc$ and $\{q_j\}:=R_j\cap S_\Fc$, and define
\begin{equation}\label{onegj}
\oG^{[j]}_{\Fc,\eta}:=\tG_N(x_{q_j},x_{v_{p_j}})-\tG_N(x_{q_j},x_{u_{\varphi(p_j),1}}).
\end{equation}

For $\eta\in\mathcal V_\Fc$, let 
$$ c_\eta:=\prod_{1\leq\ell\leq\mathsf t}{(-1)^{|\eta_\ell(F_\ell)|-1}\over |\eta_\ell(F_\ell)|\binom{r_\ell}{|\eta_\ell(F_\ell)|}}. $$

For any finite set $T$ we write $X^T:=\prod_{s\in T}X$, with one coordinate $x_s$ for each $s\in T$.
For each $j\notin J_\Fc$, integrating \eqref{onegj} against $K_N(x_{q_j},x_{q_j})\,\omega^d(x_{q_j})$ gives a difference of the function $\fp_N$ from \eqref{pN}. Accordingly, for fixed $\Fc$ and $\eta$ define the integral
\begin{align*}
\oI_{\Fc,\eta}:=\int_{X^{T_\Fc}} \prod_{1\leq\ell\leq \mathsf t}\oK(\mathbf{x}_{F_\ell})\prod_{j\in J_\Fc}\oG^{[j]}_{\Fc,\eta} \prod_{j\in[k]\setminus J_\Fc}\big(\fp_N(x_{v_{p_j}})-\fp_N(x_{u_{\varphi(p_j),1}})\big)\prod_{s\in T_\Fc}\omega^d(x_s).
\end{align*}
Applying \cite[Proposition~6.3]{wu-clt-1}, with $\omega^d$ as the reference measure, we have the following formula for the cumulants of $\Ec_N$.

\begin{proposition}\label{prop-new-formula}
For $k\geq2$ and $N\geq2k$,
$$ \kappa_k(\Ec_N)=\sum_{\Fc\in\oP([2k])\atop\Fc\vee\Rc_k=\{[2k]\}}\sum_{\eta\in\mathcal V_\Fc}c_\eta\,\oI_{\Fc,\eta}. $$
\end{proposition}

\subsection{Integration with the first points fixed}
Fix $\Fc\in\oP([2k])$ with $\Fc\vee\Rc_k=\{[2k]\}$ and $\eta\in\mathcal V_\Fc$.
For $1\leq\ell\leq\mathsf t$ and $2\leq h\leq r_\ell$, let
$$ \sd_{\ell,h}:=\dist(x_{u_{\ell,1}},x_{u_{\ell,h}}),\qquad \sd_\ell:=\max_{2\leq h\leq r_\ell}\sd_{\ell,h}. $$
Put $L_\Fc:=\{j\in J_\Fc:\varphi(2j-1)\ne\varphi(2j)\}$. For $j\in L_\Fc$, let
$$ \sD_j:=\dist \big(x_{u_{\varphi(2j-1),1}},x_{u_{\varphi(2j),1}} \big). $$

\begin{lemma}\label{lem-green-connected}
With $W$ as in Section~\ref{sec-green},
$$ |\oI_{\Fc,\eta}|\lesssim_k N^{\mathsf t}\big(\alpha_N^{-1/2}[\fp_N]_{\Lip}\big)^{|S_\Fc|}\int_{X^{\mathsf t}}\prod_{j\in L_\Fc}W(\sqrt{\alpha_N}\,\sD_j)\prod_{1\leq\ell\leq \mathsf t}\omega^d(x_{u_{\ell,1}}). $$
\end{lemma}

\begin{proof}
Fix  $(x_{u_{\ell,1}})_{1\leq\ell\leq\mathsf t}\in X^{\mathsf t}$. We may assume   $\sD_j>0$ for every $j\in L_\Fc$  because the   set $\{\sD_j=0\}$ has zero $(\omega^d)^{\otimes\mathsf t}$-measure.
Applying the triangle inequality to successive points in $\mathbf{x}_{F_\ell}$ gives
$$ \sum_{2\leq h\leq r_\ell}\sd_{\ell,h}\leq(r_\ell-1)\sd_\ell\leq(2k-1)\sum_{1\leq h\leq r_\ell}\dist(x_{u_{\ell,h}},x_{u_{\ell,h+1}}). $$
Thus, taking $c_k:=c/(2k-1)$ with $c$ from \eqref{lem-globalber}, we get
\begin{align}
&|\oK(\mathbf{x}_{F_\ell})|\prod_{2\leq h\leq r_\ell}\omega^d(x_{u_{\ell,h}})\lesssim_k N^{r_\ell}\prod_{2\leq h\leq r_\ell}e^{-c_k\sqrt{\alpha_N}\,\sd_{\ell,h}}\omega^d(x_{u_{\ell,h}})  \nonumber\\
&=N^{r_\ell}\alpha_N^{-d(r_\ell-1)}\prod_{2\leq h\leq r_\ell}\dd\mu_{N,x_{u_{\ell,1}}}^{c_k}(x_{u_{\ell,h}}) \lesssim_k N\prod_{2\leq h\leq r_\ell}\dd\mu_{N,x_{u_{\ell,1}}}^{c_k}(x_{u_{\ell,h}}). \label{Nt}
\end{align}
Here $\mu_{N,x}^{c}$ was defined in Section~\ref{sec-green}. With $x_{u_{\ell,1}}$ fixed, the remaining variables have labels in $T_\Fc\setminus\{u_{\ell,1}:1\leq\ell\leq \mathsf t\}$. On their product space define
$$ \dd\mu:=\prod_{1\leq\ell\leq \mathsf t}\prod_{2\leq h\leq r_\ell}\dd\mu_{N,x_{u_{\ell,1}}}^{c_k}(x_{u_{\ell,h}}),\qquad \norm{f}_{L^k(\mu)}:=\Big(\int_{X^{|T_\Fc|-\mathsf t}}|f|^k\,\dd\mu\Big)^{1/k}. $$
By \eqref{exponential-int} with $a=0$, each measure in the product has $O_k(1)$ mass. There are at most $2k$ such measures, so the same bound holds for the product of the masses over any subset of these measures.

For $j\notin J_\Fc$, by \eqref{exponential-int} we have
\begin{align*}
\norm{\fp_N(x_{v_{p_j}})-\fp_N(x_{u_{\varphi(p_j),1}})}_{L^k(\mu)}&\leq[\fp_N]_{\Lip}\norm{\dist(x_{v_{p_j}},x_{u_{\varphi(p_j),1}})}_{L^k(\mu)}\lesssim_k \alpha_N^{-1/2}[\fp_N]_{\Lip}.
\end{align*}

For $j\in J_\Fc\setminus L_\Fc$, we have $\varphi(2j-1)=\varphi(2j)$. The last term of \eqref{nogj} is zero. If $v_{2j-1}=v_{2j}$, the first term of \eqref{nogj} is also zero and $\oG^{[j]}_{\Fc,\eta}=-2\tG_N(x_{u_{\varphi(2j-1),1}},x_{v_{2j}})$. If $v_{2j-1}\ne v_{2j}$, the first term contains two distinct integration variables in $F_{\varphi(2j-1)}$, each integrated against $\mu_{N,x_{u_{\varphi(2j-1),1}}}^{c_k}$. The two estimates of Lemma~\ref{lem-weighted-G-log} with $x=y=x_{u_{\varphi(2j-1),1}}$ therefore give
$$ \norm{\oG^{[j]}_{\Fc,\eta}}_{L^k(\mu)}\lesssim_k1 \quad\text{for}\quad j\in J_\Fc\setminus L_\Fc. $$

For $j\in L_\Fc$, since $\sD_j>0$, $v_{2j-1}\ne v_{2j}$, and $\mu$ has a density with respect to the product volume of the remaining variables, each pair of arguments in \eqref{nogj} lies in $X^2\setminus\Delta$ $\mu$-almost everywhere, so the shifts sum to $(1-1-1+1)(\log\alpha_N)/2=0$ and
$$ \oG^{[j]}_{\Fc,\eta}=\oG(x_{u_{\varphi(2j-1),1}},x_{v_{2j-1}},x_{u_{\varphi(2j),1}},x_{v_{2j}}). $$
Applying \eqref{mixed-moment} with $p=k$, $c=c_k$, $x=x_{u_{\varphi(2j-1),1}}$, $x'=x_{v_{2j-1}}$, $y=x_{u_{\varphi(2j),1}}$, and $y'=x_{v_{2j}}$ yields
$$ \norm{\oG^{[j]}_{\Fc,\eta}}_{L^k(\mu)}\lesssim_k W(\sqrt{\alpha_N}\,\sD_j) \quad\text{for}\quad j\in L_\Fc. $$

 Therefore, by H\"older's inequality, we deduce that
\begin{align*}
&\int_{X^{|T_\Fc|-\mathsf t}}\prod_{j\in J_\Fc}|\oG^{[j]}_{\Fc,\eta}|\prod_{j\in[k]\setminus J_\Fc}|\fp_N(x_{v_{p_j}})-\fp_N(x_{u_{\varphi(p_j),1}})|\,\dd\mu\\
&\leq\prod_{j\in J_\Fc}\norm{\oG^{[j]}_{\Fc,\eta}}_{L^k(\mu)}\prod_{j\in[k]\setminus J_\Fc}\norm{\fp_N(x_{v_{p_j}})-\fp_N(x_{u_{\varphi(p_j),1}})}_{L^k(\mu)}\\
&\lesssim_k\big(\alpha_N^{-1/2}[\fp_N]_{\Lip}\big)^{|S_\Fc|}\prod_{j\in L_\Fc}W(\sqrt{\alpha_N}\,\sD_j).
\end{align*}
Combining with \eqref{Nt}, we finish the proof of the lemma.
\end{proof}

\subsection{Integration over the first points}
Fix $\Fc\in\oP([2k])$ with $\Fc\vee\Rc_k=\{[2k]\}$ and $\eta\in\mathcal V_\Fc$.
Using the indices from Lemma~\ref{lem-block-order}, put
$$ E_\Fc:=\{\se_\ell:1\leq\ell<\mathsf t\}\subseteq L_\Fc. $$

\begin{proposition}\label{prop-green-config-bound}
For $k\geq2$ and $N\geq2k$, we have
$$ |\oI_{\Fc,\eta}|\lesssim_k N^{\mathsf t}\alpha_N^{1-\mathsf t}\big(\alpha_N^{-1/2}[\fp_N]_{\Lip}\big)^{|S_\Fc|}\begin{cases}(\log N)^{k-|S_\Fc|},&d=1,\\1,&d\geq2.\end{cases} $$
\end{proposition}

\begin{proof}
Take $a=1+(\log N)^{-1}$ for $d=1$ and $a=3/2$ for $d\geq2$. Put $a':={a\over a-1}$. For the integral in Lemma~\ref{lem-green-connected}, H\"older's inequality gives
\begin{align}
 \int_{X^{\mathsf t}}\prod_{j\in L_\Fc}W(\sqrt{\alpha_N}\,\sD_j)\prod_{1\leq\ell\leq\mathsf t}\omega^d(x_{u_{\ell,1}}) \leq\Big(\int_{X^{\mathsf t}}\prod_{j\in E_\Fc}W(\sqrt{\alpha_N}\,\sD_j)^a\prod_{1\leq\ell\leq\mathsf t}\omega^d(x_{u_{\ell,1}})\Big)^{1/a} \nonumber \\
 \times\Big(\int_{X^{\mathsf t}}\prod_{j\in L_\Fc\setminus E_\Fc}W(\sqrt{\alpha_N}\,\sD_j)^{a'}\prod_{1\leq\ell\leq\mathsf t}\omega^d(x_{u_{\ell,1}})\Big)^{1/a'}.\label{eq-green-first-points}
\end{align}

In the first factor of \eqref{eq-green-first-points}, integrate $x_{u_{\ell,1}}$ in increasing order of $\ell$. For $1\leq\ell<\mathsf t$, Lemma~\ref{lem-block-order} says that $\sD_{\se_h}$ is independent of $x_{u_{\ell,1}}$ for $\ell<h<\mathsf t$. Since $\int_X\omega^d(x_{u_{\mathsf t,1}})=1$, successive integration gives
\begin{align*}
&\Big(\int_{X^{\mathsf t}}\prod_{j\in E_\Fc}W(\sqrt{\alpha_N}\,\sD_j)^a\prod_{1\leq\ell\leq\mathsf t}\omega^d(x_{u_{\ell,1}})\Big)^{1/a}\\
&\leq\prod_{1\leq\ell<\mathsf t}\Big(\sup_{(x_{u_{h,1}})_{\ell<h\leq\mathsf t}\in X^{\mathsf t-\ell}}\int_X W(\sqrt{\alpha_N}\,\sD_{\se_\ell})^a\,\omega^d(x_{u_{\ell,1}})\Big)^{1/a}\\
&\leq\Big(\sup_{x\in X}\int_X W\big(\sqrt{\alpha_N}\,\dist(x,y)\big)^a\,\omega^d(y)\Big)^{(\mathsf t-1)/a}\lesssim_k \alpha_N^{1-\mathsf t}\begin{cases}
(\log N)^{\mathsf t-1},&d=1,\\
1,&d\geq2,
\end{cases}
\end{align*}
where the last bound follows from \eqref{W-moment-scaled}.

For $j\in L_\Fc\setminus E_\Fc$, take $x=x_{u_{\varphi(2j-1),1}}$ and $y=x_{u_{\varphi(2j),1}}$. The indices $\varphi(2j-1)$ and $\varphi(2j)$ are distinct, and the remaining integrations have mass one. Tonelli's theorem and \eqref{W-moment} at exponent $ka'$ give
\begin{align*}
\Big(\int_{X^{\mathsf t}}W(\sqrt{\alpha_N}\,\sD_j)^{ka'}\prod_{1\leq\ell\leq\mathsf t}\omega^d(x_{u_{\ell,1}})\Big)^{1/(ka')}\lesssim ka'.
\end{align*}
Since $|L_\Fc\setminus E_\Fc|\leq k$, applying H\"older's inequality with exponent $k$ and $k-|L_\Fc\setminus E_\Fc|$ factors equal to one, we get
\begin{align*}
&\Big(\int_{X^{\mathsf t}}\prod_{j\in L_\Fc\setminus E_\Fc}W(\sqrt{\alpha_N}\,\sD_j)^{a'}\prod_{1\leq\ell\leq\mathsf t}\omega^d(x_{u_{\ell,1}})\Big)^{1/a'}\\
&\leq\prod_{j\in L_\Fc\setminus E_\Fc}\Big(\int_{X^{\mathsf t}}W(\sqrt{\alpha_N}\,\sD_j)^{ka'}\prod_{1\leq\ell\leq\mathsf t}\omega^d(x_{u_{\ell,1}})\Big)^{1/(ka')} \lesssim_k(a')^{|L_\Fc|-\mathsf t+1}.
\end{align*}

For $d\geq2$,   $a'=3$ and $3^{|L_\Fc|-\mathsf t+1}\leq3^k$. For $d=1$, $a'=1+\log N\leq2\log N$. Thus,
$$ (\log N)^{\mathsf t-1}(a')^{|L_\Fc|-\mathsf t+1}\leq 2^k(\log N)^{|L_\Fc|}\leq2^k(\log N)^{k-|S_\Fc|}. $$
The last inequality uses $L_\Fc\subseteq J_\Fc$, \eqref{block-counts}, and $\log N>1$. Substituting the two bounds into \eqref{eq-green-first-points} and applying Lemma~\ref{lem-green-connected} proves the proposition.
\end{proof}

\begin{proposition}\label{prop-green-pair-cycles}
Let $d\geq2$, $k\geq3$, and $N\geq2k$.   If $\mathsf t=k$, then $S_\Fc=\varnothing$ and
$$ |\oI_{\Fc,\eta}|\lesssim_k N^k\alpha_N^{-k}. $$
\end{proposition}

\begin{proof}
By \eqref{block-counts}, $2k\leq\sum_{1\leq\ell\leq k}r_\ell=2k-|S_\Fc|\leq2k$. Thus $S_\Fc=\varnothing$ and $r_\ell=2$ for every $\ell\in[k]$. A pair $R_j=F_\ell$ would be a proper block of $\Fc\vee\Rc_k$. Hence $R_j\ne F_\ell$ for all $j,\ell$, and $L_\Fc=J_\Fc=[k]$.

We now reorder the blocks of $\Fc$ inductively. Let $F_1=\{s_1,t_1\}$. Given $F_\ell=\{s_\ell,t_\ell\}$, let $R_{j_\ell}=\{t_\ell,s_{\ell+1}\}$ be the pair containing $t_\ell$. If $s_{\ell+1}$ belongs to a block outside $F_1,\dots,F_\ell$, list that block next as $F_{\ell+1}=\{s_{\ell+1},t_{\ell+1}\}$. As long as $F_1,\dots,F_\ell$ are distinct, we have
$$ \big(\cup_{1\leq m\leq\ell}F_m\big)\setminus\big(\cup_{1\leq m<\ell}R_{j_m}\big)=\{s_1,t_\ell\}. $$
Thus $R_{j_\ell}$ is distinct from the earlier pairs. If $s_{\ell+1}\in\bigcup_{1\leq m\leq\ell}F_m$, the disjointness of the pairs and the displayed identity give $s_{\ell+1}\in\{s_1,t_\ell\}\setminus\{t_\ell\}=\{s_1\}$. Hence
$$ \bigcup_{1\leq m\leq\ell}F_m=\Big(\bigcup_{1\leq m<\ell}R_{j_m}\Big)\cup\{s_1,t_\ell\}=\bigcup_{1\leq m\leq\ell}R_{j_m}. $$
This is a nonempty union of blocks of both $\Fc$ and $\Rc_k$. Since $\Fc\vee\Rc_k=\{[2k]\}$, it equals $[2k]$, so $\ell=k$ and $s_{k+1}=s_1$.

For the reordered blocks, set $u_{\ell,1}:=\min F_\ell$ and $u_{k+\ell,1}:=u_{\ell,1}$ for $1\leq\ell\leq k$. Then
$\sD_{j_\ell}=\dist(x_{u_{\ell,1}},x_{u_{\ell+1,1}})$.
By Lemma~\ref{lem-green-connected} and the bound $W(r)\leq r^{-2}$ for $r>0$, we obtain
\begin{align*}
|\oI_{\Fc,\eta}|\lesssim_k N^k\int_{X^k}\prod_{1\leq\ell\leq k}W(\sqrt{\alpha_N}\,\sD_{j_\ell})\prod_{1\leq\ell\leq k}\omega^d(x_{u_{\ell,1}})\lesssim_k N^k\alpha_N^{-k}\int_{X^k}\prod_{1\leq\ell\leq k}\sD_{j_\ell}^{-2}\prod_{1\leq\ell\leq k}\omega^d(x_{u_{\ell,1}}).
\end{align*}
For $\sD_{j_\ell}>0$ for every $\ell$, we can rewrite
$$ \prod_{1\leq\ell\leq k}\sD_{j_\ell}^{-2}=\prod_{h\in[k]}\Big(\prod_{\ell\in[k]\setminus\{h\}}\sD_{j_\ell}^{-2k/(k-1)}\Big)^{1/k}. $$
Fix $h\in[k]$. We will integrate $x_{u_{\ell,1}}$ in increasing order for $h<\ell\leq h+k$. At each step $h<\ell<h+k$, the only remaining factor depending on $x_{u_{\ell,1}}$ is $\dist(x_{u_{\ell,1}},x_{u_{\ell+1,1}})^{-2k/(k-1)}$. Since $\int_X\omega^d(x_{u_{h+k,1}})=1$, we obtain
\begin{align*}
&\int_{X^k}\prod_{\ell\in[k]\setminus\{h\}}\sD_{j_\ell}^{-2k/(k-1)}\prod_{1\leq\ell\leq k}\omega^d(x_{u_{\ell,1}})\\
&=\int_{X^k}\prod_{h<\ell<h+k}\dist(x_{u_{\ell,1}},x_{u_{\ell+1,1}})^{-2k/(k-1)}\prod_{h<\ell\leq h+k}\omega^d(x_{u_{\ell,1}})\\
&\leq\Big(\sup_{x\in X}\int_X\dist(x,y)^{-2k/(k-1)}\,\omega^d(y)\Big)^{k-1}\lesssim_k1.
\end{align*}
Here the radial integral converges since $2k/(k-1)\leq3<2d$.
H\"older's inequality with exponent $k$ therefore gives
\begin{align*}
\int_{X^k}\prod_{1\leq\ell\leq k}\sD_{j_\ell}^{-2}\prod_{1\leq\ell\leq k}\omega^d(x_{u_{\ell,1}})\leq\prod_{h\in[k]}\Big(\int_{X^k}\prod_{\ell\in[k]\setminus\{h\}}\sD_{j_\ell}^{-2k/(k-1)}\prod_{1\leq\ell\leq k}\omega^d(x_{u_{\ell,1}})\Big)^{1/k}\lesssim_k1.
\end{align*}
This proves the proposition.
\end{proof}

\subsection{Bounds for the cumulants and the Gaussian limit}
\begin{proof}[Proof of Theorem~\ref{thm-green-energy-cumulants}]
Fix integers $k\geq3$ and $N\geq2k$, a partition $\Fc\in\oP([2k])$ with $\Fc\vee\Rc_k=\{[2k]\}$, and $\eta\in\mathcal V_\Fc$. Put $\mathsf s:=|S_\Fc|$. By \eqref{block-counts}, $\mathsf t-1+\mathsf s\leq k$ and $\mathsf t\leq k$. We have $N\alpha_N^{-1}\simeq N^{1-1/d}$, and \eqref{pN-bounds} gives
$$ \alpha_N^{-1/2}[\fp_N]_{\Lip}\lesssim\alpha_N^{-1/2}n^{d-\sm}\simeq N^{1-(2\sm+1)/(2d)}. $$
Substituting these bounds in Proposition~\ref{prop-green-config-bound} gives
$$ |\oI_{\Fc,\eta}|\lesssim_k N^{1+(\mathsf t-1)(1-1/d)+\mathsf s(1-(2\sm+1)/(2d))}\begin{cases}(\log N)^{k-\mathsf s},&d=1,\\1,&d\geq2.\end{cases} $$

\smallskip
\noindent\textbf{Case 1.} Suppose $d=1$. If $\sm=0$, then $\log N\lesssim N^{1/2}$, so
$$ |\oI_{\Fc,\eta}|\lesssim_k N^{1+\mathsf s/2}(\log N)^{k-\mathsf s}\lesssim_k N^{1+k/2}. $$
If $\sm\geq1$, then $1-(2\sm+1)/2\leq-1/2$, which gives
$$ |\oI_{\Fc,\eta}|\lesssim_k N^{1-\mathsf s/2}(\log N)^{k-\mathsf s}\leq N(\log N)^k. $$
These are the two bounds in dimension one.

\smallskip
\noindent\textbf{Case 2.} Suppose $d\geq2$ and $\sm=0$. Since $1-1/d\leq1-1/(2d)$ and $\mathsf t-1+\mathsf s\leq k$,
$$ |\oI_{\Fc,\eta}|\lesssim_k N^{1+(\mathsf t-1+\mathsf s)(1-1/(2d))}\leq N^{1+k(1-1/(2d))}. $$
This proves the first bound in higher dimensions.

\smallskip
\noindent\textbf{Case 3.} Suppose $d\geq2$ and $\sm\geq1$. If $\mathsf t=k$, Proposition~\ref{prop-green-pair-cycles} gives
$$ |\oI_{\Fc,\eta}|\lesssim_k N^k\alpha_N^{-k}\simeq N^{k(1-1/d)}. $$
If $\mathsf t\leq k-1$ and $\mathsf s\leq1$, then $N^{\mathsf s(1-(2\sm+1)/(2d))}\leq1+N^{2-(2\sm+1)/d}$. Using $1+(k-2)(1-1/d)\leq k(1-1/d)$, we obtain
\begin{align*}
|\oI_{\Fc,\eta}| \lesssim_k N^{1+(k-2)(1-1/d)}\big(1+N^{2-(2\sm+1)/d}\big) \leq N^{k(1-1/d)}\big(1+N^{1-(2\sm-1)/d}\big).
\end{align*}
If $\mathsf s\geq2$, then $\mathsf t-1+\mathsf s\leq k$ and $2\sm-1>0$, so
$$ |\oI_{\Fc,\eta}|\lesssim_k N^{1+(\mathsf t-1+\mathsf s)(1-1/d)-\mathsf s(2\sm-1)/(2d)}\leq N^{k(1-1/d)+1-(2\sm-1)/d}. $$
Summing over $\Fc,\eta$ in Proposition~\ref{prop-new-formula} gives
$$ |\kappa_k(\Ec_N)|\lesssim_k N^{k(1-1/d)}\big(1+N^{1-(2\sm-1)/d}\big). $$
The exponent $1-(2\sm-1)/d$ is positive for $2\sm<d+1$ and nonpositive for $2\sm\geq d+1$. This gives the last two bounds.
\end{proof}

\begin{proof}[Proof of Theorem~\ref{thm-main}]
By Theorem~\ref{thm-var-asymptotics}, $\Var(\Ec_N)>0$ for all sufficiently large $N$. Put
$$ Y_N:={\Ec_N-\bE(\Ec_N)\over\sqrt{\Var(\Ec_N)}}. $$
Then $\kappa_1(Y_N)=0$, $\kappa_2(Y_N)=1$ and $\kappa_k(Y_N)=\Var(\Ec_N)^{-k/2}\kappa_k(\Ec_N)$ for $k\geq3$.

If $\sm=0$, the exponent of $N$ after normalization is $$1+k\big(1-1/(2d)\big)-(k/2)(3-1/d)=1-k/2.$$ If $d\geq2$, $\sm\geq1$ and $2\sm<d+1$, it is
\begin{align*}
k(1-1/d)+1-(2\sm-1) /d-  \big(3-(2\sm+1)/ d \big)k/2=(k-2)(2\sm-d-1)/(2d).
\end{align*}
Consequently Theorems~\ref{thm-var-asymptotics} and~\ref{thm-green-energy-cumulants} yield
$$ |\kappa_k(Y_N)|\lesssim_k\begin{cases}N^{1-k/2},&\sm=0,\\N^{1-k/2}(\log N)^k,&d=1,\ \sm\geq1,\\(\log N)^{-k/2},&d=2,\ 2\sm\geq3,\\N^{(k-2)(2\sm-d-1)/(2d)},&d\geq2,\ \sm\geq1,\ 2\sm<d+1.\end{cases} $$
All four bounds tend to zero for fixed $k$, which shows $Y_N\to\mathcal N(0,1)$ in law.
\end{proof}

\medskip

\end{document}